\documentclass[11pt,a4paper,reqno]{amsart}
\usepackage[T1]{fontenc}
\usepackage{lmodern}
\usepackage{amssymb,mathtools}
\usepackage[width=154mm,height=238mm,headsep=7mm,headheight=14pt,centering]{geometry}
\usepackage[expansion=false]{microtype}
\usepackage{enumitem}
\usepackage{xcolor}
\definecolor{linkblue}{RGB}{23,54,107}
\usepackage[bookmarksnumbered=true,colorlinks=true,linkcolor=linkblue,
  citecolor=linkblue,urlcolor=linkblue,pdfdisplaydoctitle=true]{hyperref}

\setlist[enumerate,1]{label=\textup{(\arabic*)},leftmargin=2.4em,itemsep=3pt,topsep=4pt}
\allowdisplaybreaks[1]
\numberwithin{equation}{section}
\newtheorem{mainthm}{Theorem}
\newtheorem{maincor}[mainthm]{Corollary}
\newtheorem{prop}{Proposition}[section]
\newtheorem{lem}[prop]{Lemma}
\newtheorem{thm}[prop]{Theorem}
\newtheorem{cor}[prop]{Corollary}
\theoremstyle{definition}
\newtheorem{exmp}[prop]{Example}

\newcommand\eM{\mathcal M}
\newcommand{\Mod}[1]{{\eM_{#1}}}

\newcommand{\C}{\mathbb C}
\newcommand{\Z}{\mathbb Z}
\newcommand{\F}{\mathbb F}
\newcommand{\M}{\mathbb M}
\newcommand{\vac}{\mathbf 1}
\newcommand{\Cat}{\mathcal C}
\newcommand{\cE}{\mathcal E}
\newcommand{\cZ}{\mathcal Z}
\newcommand{\Sym}{\mathfrak S}
\newcommand{\id}{\mathrm{id}}
\newcommand{\wt}{\operatorname{wt}}
\newcommand{\av}{\operatorname{Av}}
\newcommand{\Fun}{\C^{H}}
\newcommand{\grp}{\C[H]}
\newcommand{\Cx}{\C^\times}
\newcommand{\fl}{\mathcal F}
\newcommand{\pr}{\operatorname{pr}}
\newcommand{\ax}[1]{\href{https://arxiv.org/abs/#1}{arXiv:\nolinkurl{#1}}}
\DeclareMathOperator{\Aut}{Aut}
\DeclareMathOperator{\Out}{Out}
\DeclareMathOperator{\Hom}{Hom}
\DeclareMathOperator{\End}{End}
\DeclareMathOperator{\Rep}{Rep}
\newcommand{\Vects}{\mathrm{Vec}}
\DeclareMathOperator{\FPdim}{FPdim}
\DeclareMathOperator{\tr}{tr}
\DeclareMathOperator{\gr}{gr}
\DeclareMathOperator{\GL}{GL}
\DeclareMathOperator{\PSL}{PSL}
\DeclareMathOperator{\Span}{span}
\DeclareMathOperator{\Irr}{Irr}

\begin{document}
\title[Finite groups and holomorphic vertex operator algebras]
{Finite groups as full automorphism groups of holomorphic vertex operator algebras}

\author{Chongying Dong}
\address{Department of Mathematics, University of California, Santa Cruz, CA 95064}
\email{dong@ucsc.edu}

\author{Li Ren}
\address{Department of Mathematics, Sichuan University, Chengdu, 610064, China}
\email{RenL@scu.edu.cn}
\thanks{Li Ren was supported by NSFC grant~12571029.}
\author{Haowu Wang}
\address{School of Mathematics and Statistics, Wuhan University,
Wuhan 430072, Hubei, China}
\email{haowu.wangmath@whu.edu.cn}

\makeatletter
\@ifundefined{subjclassname@2020}{%
  \@namedef{subjclassname@2020}{\textup{2020} Mathematics Subject Classification}}{}
\makeatother

\begin{abstract}
For every finite group $G$ and every sufficiently large integer $m$,
we construct a strongly rational holomorphic vertex operator algebra
$V$ of central charge $3456m$ with $V_1=0$ and $\dim V_2=m$.
The full automorphism group of $V$ is isomorphic to $G$ and acts
faithfully on $V_2$. To each nonempty finite simple
graph $\Gamma$ of minimum degree at least three we associate such
an algebra with $m=|E(\Gamma)|$ and $G=\Aut(\Gamma)$. The
weight-two subspace $V_2$ is the permutation module on the edges
of $\Gamma$. We show that the algebra structure on $V_2$, together
with the action of the operators $u_1$, $u\in V_2$, on $V_4$,
determines $\Gamma$ up to isomorphism. The construction uses two
holomorphic extensions of a common fixed-point subalgebra. We also
give a short and direct proof of Riesen's theorem that,
for vertex operator algebras of CFT type,
$C_2$-cofiniteness and strong rationality are preserved under
taking fixed points of finite groups of automorphisms.
\end{abstract}
\maketitle

\section{Introduction}\label{sec:intro}

Let $G$ be a finite group. Is there a vertex operator algebra $V$
whose full automorphism group is isomorphic to $G$? Can $V$ be
chosen to be of CFT type? Griess raised these questions in
\cite[Topic~4.1]{G1} (see also \cite[Section~24.1]{G2}). We answer
both questions in the affirmative. In fact, we can take $V$ to be
holomorphic with $V_1=0$.

A well-known example is the moonshine vertex operator algebra
$V^\natural$ constructed by Frenkel, Lepowsky and Meurman \cite{FLM}.
Its full automorphism group is the Monster simple group $\M$, which
acts faithfully on $V^\natural_2$. It is easy to realize any finite
group $G$ as a subgroup of the automorphism group of a holomorphic
vertex operator algebra. Indeed, index the tensor factors of
$(V^\natural)^{\otimes |G|}$ by the elements of $G$ and let $G$ act
on the indices by left multiplication. The automorphism group of
this tensor product contains the full symmetric group on $G$ as
well as a copy of $\M$ for each tensor factor. The difficulty is to
realize $G$ as the full automorphism group.

We work over $\C$ and use left modules throughout. A vertex operator
algebra $V$ is of \emph{CFT type} if $V=\bigoplus_{n\geq 0}V_n$ and
$V_0=\C\vac$. We call $V$ \emph{strongly rational} if it is simple,
self-contragredient, rational, $C_2$-cofinite and of CFT type.
A strongly rational vertex operator algebra $V$ is \emph{holomorphic}
if every irreducible $V$-module is isomorphic to $V$. An automorphism
of $V$ is a linear isomorphism $\sigma:V\to V$ that fixes the vacuum
$\vac$ and the conformal vector $\omega$ and satisfies
$\sigma Y(u,z)\sigma^{-1}=Y(\sigma u,z)$ for all $u\in V$.
We denote the group of all such automorphisms by $\Aut(V)$.

Our main result is the following.

\begin{mainthm}\label{thm:group}
Let $G$ be a finite group. For every sufficiently large integer $m$
there exists a strongly rational holomorphic vertex operator algebra
$V$ such that
\[
 c(V)=3456m,\qquad V_1=0,\qquad \dim V_2=m,\qquad \Aut(V)\cong G.
\]
Moreover, $G$ acts faithfully on $V_2$.
\end{mainthm}

In particular, there are infinitely many inequivalent strongly rational
holomorphic vertex operator algebras with trivial automorphism group.
We will prove Theorem~\ref{thm:group} by associating a vertex operator
algebra to a graph. We use the conventions
\[
 Y(u,z)=\sum_{n\in\Z}u_nz^{-n-1},\qquad
 Y(\omega,z)=\sum_{n\in\Z}L(n)z^{-n-2}.
\]
For $V$ of CFT type with $V_1=0$, the weight-two subspace $V_2$ is a
commutative algebra with product $u\cdot v=u_1v$ and identity
$\omega/2$. Indeed, for $u,v\in V_2$, skew symmetry gives
\[
 u_1v=v_1u-L(-1)v_2u+\tfrac12 L(-1)^2v_3u=v_1u
\]
since $v_2u\in V_1$ and $v_3u\in\C\vac$. Also $\omega_1u=L(0)u=2u$.

\begin{mainthm}\label{thm:graph}
Let $\Gamma=(X,E)$ be a nonempty finite simple graph of minimum degree
at least three. There is a strongly rational holomorphic vertex operator
algebra $V$ with conformal vector $\omega$ such that
\[
       c(V)=3456|E|,\qquad V_1=0,\qquad \Aut(V)\cong\Aut(\Gamma).
\]
There are mutually orthogonal Virasoro vectors $\omega_e$, $e\in E$,
each of central charge $3456$, satisfying
\[
 \omega=\sum_{e\in E}\omega_e,\qquad
 V_2=\bigoplus_{e\in E}\C\omega_e,\qquad
 (\omega_e)_1\omega_f=2\delta_{e,f}\omega_e .
\]
Under this isomorphism, the automorphism of $V$ corresponding to
$\sigma\in\Aut(\Gamma)$ sends $\omega_e$ to $\omega_{\sigma(e)}$.
\end{mainthm}

In Theorem~\ref{thm:graph} the automorphism group of the algebra
$V_2$ is the full symmetric group on $E$. Indeed, the primitive
idempotents of $V_2$ are precisely the $\omega_e/2$. We will show
that a permutation of these idempotents extends to an automorphism
of $V$ if and only if it is induced by an automorphism of $\Gamma$.
When such an extension exists, it is unique. For example, if
$\Gamma$ is the complete graph on four vertices, then
$|\Aut(V_2)|=6!=720$, but only $4!=24$ of these automorphisms
extend to $V$.

The algebra $V_2$ determines the number of edges of $\Gamma$.
In Proposition~\ref{prop:reconstruction} we show that the dimensions
of simultaneous eigenspaces of the operators $(\omega_e)_1$ on $V_4$
determine which pairs of edges share a vertex. This recovers the line
graph of $\Gamma$. Whitney's theorem \cite{Whitney}, applied to each
connected component, then determines $\Gamma$ up to isomorphism.
In particular, nonisomorphic graphs give nonisomorphic vertex operator
algebras even when the graphs have the same number of edges and
isomorphic automorphism groups.

By a theorem of Frucht \cite{Fr}, every finite group is the
automorphism group of a finite cubic graph. To obtain an explicit
bound on the central charge, we give a construction in terms of
generators of $G$. Let $d(G)$ be the minimum number of generators
of $G$, with $d(1)=0$.

\begin{maincor}\label{cor:bound}
For every finite group $G$, there exists a strongly rational holomorphic
vertex operator algebra $V$ with $V_1=0$ and $\Aut(V)\cong G$ such
that $G$ acts faithfully on $V_2$ and
\[
 0<c(V)=3456\dim V_2\leq 3456(3|G|+1)\bigl(\max\{2,d(G)\}+1\bigr).
\]
\end{maincor}

We now explain the main ideas in the proof of Theorem~\ref{thm:graph}.
For each edge $e=\{x,y\}$, let $P_e$ be the tensor product of $12^2$
copies of $V^\natural$ indexed by the maps from $e$ to a fixed set
of size $12$. To each vertex $x$ we assign a copy of the Mathieu
group $M_{11}$. It acts on the $x$-coordinate of the index set of
$P_e$ for every edge $e$ incident with $x$. The Monster acts
diagonally on all the copies of $V^\natural$. Set
\[
 W=\bigotimes_{e\in E}P_e,\qquad H=\M\times M_{11}^{\,X},
 \qquad U=W^H .
\]
Two distinct edges $e$ and $f$ share a vertex if and only if some
factor of $M_{11}^{\,X}$ acts nontrivially on both $P_e$ and $P_f$.
We use this observation to identify $N_{\Aut(W)}(H)/H$ with
$\Aut(\Gamma)$.

Since $H$ is nonsolvable, we use Riesen's theorem \cite{Riesen} to
conclude that $U=W^H$ is strongly rational. In Appendix~\ref{app:descent}
we give a short and direct proof of this theorem for vertex operator
algebras of CFT type. We use mixed derivatives and Li's filtration,
without passing to associated varieties.

We use orbifold theory to construct a second holomorphic extension
of $U$. Denote by $\Rep(H)$ the category of finite-dimensional
$H$-modules and by $\Mod{B}$ the category of ordinary modules for a
vertex operator algebra $B$. Then $\Mod{U}$ is a minimal modular
extension of $\Rep(H)$. Our choice of $12^2$ tensor factors for each
edge ensures that the associated class in $H^3(H,\Cx)$ is trivial.
Under the resulting equivalence $\Mod{U}\simeq\cZ(\Vects_H)$, the
function algebra $\C^H$ corresponds to $W$ and the group algebra
$\C[H]$ gives the second extension $V$. Every automorphism of $U$
lifts to $W$ and has a unique lift to $V$. The only irreducible
$U$-module common to the two extensions is $U$ itself.

It remains to prove that $U$ is invariant under $\Aut(V)$. This is
where the twisted $W$-modules enter. Let $\omega_e$ be the conformal
vector of $P_e$. For $S\subseteq E$, set
\[
                 V[S]=\bigcap_{e\notin S}\ker_V(\omega_e)_1 .
\]
Every irreducible $U$-summand of $V$ other than $U$ occurs in an
$h$-twisted $W$-module for some $h\neq 1$. On each such twisted
module, at least three of the operators $(\omega_e)_1$ have strictly
positive spectrum. Hence $V[S]\subseteq U$ if $|S|\leq 2$.
Conversely, the projections of $H$ onto pairs of edge factors
determine $H$ inside the product of the groups acting on the $P_e$.
The Galois correspondence then gives
\[
               U=\big\langle V[S]\mid 1\leq |S|\leq 2\big\rangle .
\]
Since $\Aut(V)$ permutes the $\omega_e$, this description of $U$
proves the required invariance.

In Section~\ref{sec:app} we state Theorem~\ref{thm:descent} and
outline its proof. Section~\ref{sec:extensions} treats the
two holomorphic extensions and the lifting of automorphisms.
In Section~\ref{sec:graph} we prove Theorem~\ref{thm:graph} and
recover the graph from the resulting vertex operator algebra.
In Section~\ref{sec:groups} we prove Corollary~\ref{cor:bound} and
Theorem~\ref{thm:group} and give two examples. In
Appendix~\ref{app:monster} we prove the bound on the exponent of
$H^4(\M,\Z)$ used in Lemma~\ref{lem:trivial}.

\section{\texorpdfstring{$C_2$}{C2}-cofiniteness and strong rationality of fixed-point algebras}\label{sec:app}

Let $H$ be a finite group of automorphisms of a vertex operator
algebra $W$ and let $U=W^H$. The following theorem is due to Riesen
\cite[Corollary~7.1 and Theorem~1.4]{Riesen}, who proved the assertion
on $C_2$-cofiniteness more generally for simple vertex algebras with a
connected nonnegative integral grading. We outline the proof for
vertex operator algebras of CFT type and give the details in
Appendix~\ref{app:descent}.

\begin{thm}\label{thm:descent}
Let $W$ be a simple vertex operator algebra of
CFT type and let $H$ be a finite subgroup of $\Aut(W)$. If $W$ is
$C_2$-cofinite, then $U=W^H$ is $C_2$-cofinite. In particular, if
$W$ is strongly rational, so is $U$.
\end{thm}

\smallskip
\noindent\emph{Idea of the proof.}
Since $W$ is $C_2$-cofinite, $U_m\subseteq C_2(W)$ for all
sufficiently large $m$. To prove that $U_m\subseteq C_2(U)$, it
suffices to write each $u\in U_m$ as a sum of terms $b_{-2}w$ with
$b\in U$ and $w\in W$. Indeed, averaging over $H$ fixes $u$ and
each $b$ and replaces each $w$ by a vector in $U$. We therefore
work modulo the span $C_2(U,W)$ of all such terms.

Fix a finite-dimensional graded subspace $X$ of $W$ and take
$a_1,\ldots,a_n\in X$. We consider the product
$Y(a_1,z_1)\cdots Y(a_n,z_n)\vac$ modulo $C_2(U,W)$. Once the poles
are cleared, sufficiently high derivatives in each variable vanish
by Lemma~\ref{lem:mixed}. Thus the regularized product is a polynomial.
Dividing by the scalar polynomial used to clear the poles introduces
no new conformal weights. For each $s\geq 1$ we obtain a common bound
$B_s$ on the weights of the coefficients for all $n\leq s$
(Corollary~\ref{cor:uniform}).

To obtain a bound independent of the number of factors, we apply
this estimate twice. Take $X$ to be a graded $H$-stable complement
of $C_2(W)$ in $W$ and put $r=|H|$. Li's associated graded algebra
is spanned by monomials with distinct derivative orders. In a
spanning monomial of length greater than $r+B_r$, at least $r$ of
these orders exceed $B_r$. By Lemma~\ref{lem:invariant}, we can
write the monomial as a sum of products, each with an invariant
factor of length at most $r$ and weight greater than $B_r$. We lift
this factor to an invariant vector in $W$. The estimate for $s=r$
shows that the lift belongs to $C_2(U,W)$ and hence to $C_2(U)$.
Since we can take the invariant factor outside the average, the
average of the product has zero image in $\gr(U/C_2(U))$. It remains
to consider monomials of length at most $r+B_r$. Applying the
estimate with $s=r+B_r$ gives the uniform weight bound $B_{r+B_r}$.

\section{Two holomorphic extensions of a fixed-point algebra}\label{sec:extensions}

Let $W$ be a strongly rational holomorphic vertex operator algebra and
$H$ a finite subgroup of $\Aut(W)$. Throughout this section we put
$U=W^H$ and $\Cat=\Mod{U}$. By Theorem~\ref{thm:descent}, $U$ is
strongly rational. In particular, $W$ and $U$ are regular
\cite[Theorem~4.5]{ABD}. We first recall some results on orbifold
theory and specify the cohomology class associated to the action of $H$.

\subsection{The modules for the fixed-point algebra}
For $g\in H$, let $W(g)$ be the unique irreducible $g$-twisted
$W$-module \cite[Theorem~2(i)]{DLM2}. We take $W(1)=W$. If $N$ is
an ordinary irreducible module, we denote its lowest conformal weight
by $h_N$. By \cite[Corollary~5.5]{DSW},
\begin{equation}\label{eq:positive}
                    h_{W(g)}>0\quad\text{if }g\neq 1 .
\end{equation}
Since $g$ fixes $U$ pointwise, restricting the twisted vertex operators
to $U$ makes $W(g)$ a $U$-module. By regularity and
\eqref{eq:positive}, we may apply \cite[Theorem~3.3]{DRX}. Thus, for
every irreducible $U$-module $N$, there exists $g\in H$ such that
\begin{equation}\label{eq:occurrence}
                        \Hom_U(N,W(g))\neq 0 .
\end{equation}
It follows that $h_N>0$ unless $N\cong U$. Indeed, any nonzero
map in \eqref{eq:occurrence} is injective and commutes with
$L(0)$. Hence $h_N\geq h_{W(g)}\geq 0$. If $h_N=0$, then $g=1$
by \eqref{eq:positive}. Since $W_0=\C\vac$, the image of $N$ contains
$\vac$ and therefore coincides with the irreducible $U$-submodule
generated by $\vac$, namely $U$. The same argument shows that $U$
occurs in $W$ with multiplicity one.

The category $\Cat$ is a modular tensor category. For an irreducible
$U$-module $N$ let $\chi_N(\tau)=\tr_N q^{L(0)-c(U)/24}$, where
$q=e^{2\pi i\tau}$. Since $U$ is the only irreducible module of
lowest weight zero, the modular transformation of the characters gives
\[
   \dim_{\Cat}N=\frac{S_{N,U}}{S_{U,U}}
       =\lim_{t\downarrow 0}\frac{\chi_N(it)}{\chi_U(it)}>0
\]
by \cite[(6.3)--(6.4)]{DSW}. Thus categorical dimensions agree with
Frobenius--Perron dimensions. We will use this fact for algebra
objects in $\Cat$.

Let $\cE$ be the full subcategory of $\Cat$ whose objects are finite
direct sums of irreducible $U$-modules occurring in $W$. The functor
\[
 \Rep(H)\longrightarrow\cE,\qquad
 X\longmapsto \Hom_H(X^*,W)
\]
is a braided tensor equivalence, and $\Cat$ is a minimal modular
extension of $\cE$ \cite[Theorems~6.1 and~6.2(4)]{DNR}. In particular,
$\FPdim\Cat=|H|^2$. Let $\Irr(H)$ be a complete set of representatives
of the isomorphism classes of irreducible $H$-modules. Then
\[
 W=\bigoplus_{X\in\Irr(H)}X^*\otimes\Hom_H(X^*,W)
\]
for the commuting actions of $H$ and $U$. The multiplicity of the $U$-module
corresponding to $X$ is $\dim X$.

We will also need the algebra structure on $W$ in $\Cat$. Let
$R=\Fun$ be the algebra of functions on $H$ with pointwise
multiplication and the left regular action $(a f)(x)=f(a^{-1}x)$.
By \cite[Theorem~6.3]{DNR}, $R$ corresponds to $W$ as an algebra.
Indeed, $R^*$ is the left regular module $\grp$, and the map
\[
 W\longrightarrow\Hom_H(\grp,W),\qquad
 w\longmapsto \bigl(x\mapsto xw\bigr)
\]
is an isomorphism with inverse given by evaluation at $1$. Under this
isomorphism, the action of $g\in H$ on $W$ corresponds to the right
translation $R_g$ on $R$
given by $(R_g f)(x)=f(xg)$. Indeed, the dual of $R_g$ sends the
basis vector $x$ to $xg$, and $(xg)w=x(gw)$. Since $R_gR_h=R_{gh}$,
these translations define a second left action of $H$ on $R$ that
commutes with the left regular action. In particular, $W^L$ corresponds
to $\C^{H/L}$ for every subgroup $L$ of $H$.
An algebra automorphism of $R$ permutes the characteristic functions
of points. If it commutes with the left regular action of $H$, the
permutation is determined by the image of $1$. Hence
\begin{equation}\label{eq:autW}
          \Aut_{\Cat\text{-alg}}(W)=\{R_g\mid g\in H\}\cong H .
\end{equation}

\subsection{The associator}
Let $A$ be an algebra object in $\Cat$. We write $\Cat_A$ for the
category of left $A$-modules in $\Cat$ and $\mu_X:A\otimes X\to X$
for the action on $X\in\Cat_A$. Suppose now that $A$ is commutative.
We denote by $\Cat_A^0$ the full subcategory of $\Cat_A$ consisting
of \emph{local} modules, that is, those $X$ for which
\[
                   \mu_X c_{X,A}c_{A,X}=\mu_X ,
\]
where $c$ is the braiding of $\Cat$.

For $X,Y\in\Cat_A$, we form $X\otimes_A Y$ using the induced
right action $r_X=\mu_X c_{X,A}:X\otimes A\to X$ on $X$ and the
given left action $\mu_Y$ on $Y$. In \cite{DNRX} one starts with
$r_X$ and takes $r_X c_{X,A}^{-1}=\mu_X$ as the left action.
Thus the two conventions give the same relative tensor product.
For a local module $X$, we also have $r_X=\mu_X c_{A,X}^{-1}$.

The algebra $W$ is condensable. Indeed, the invariant subspace of
$R=\Fun$ consists of the constant functions and has dimension one.
The map sending the characteristic function $\delta_x$ to
$\delta_x\otimes\delta_x$ is an $H$-equivariant bimodule splitting
of the multiplication. The pairing
$(f,f')\mapsto |H|^{-1}\sum_x f(x)f'(x)$ is nondegenerate. The
twist is trivial since $W$ is integrally graded. The same observations
apply to $\C^{H/L}$. We have braided tensor equivalences
\[
  \Mod{W^L}\simeq\Cat_{W^L}^0,\qquad
  \Mod{W}\simeq\Cat_W^0\simeq\Vects,
\]
where $\Vects$ denotes the category of finite-dimensional complex
vector spaces. In the first equivalence the product on $W$ over $W^L$
is induced from the product over $U$ by passage to the relative
tensor product \cite[Corollary~3.55 and Theorem~3.65]{CKM}.

For $g\in H$, let $\Cat_W(g)$ be the full subcategory of
$\Cat_W$ consisting of those $X$ for which
\[
          \mu_X c_{X,W}c_{W,X}=\mu_X(g\otimes\id_X).
\]
Precomposing both sides with $c_{X,W}$ and using naturality of the
braiding, we obtain the equivalent condition
\[
          r_X c_{W,X}c_{X,W}=r_X(\id_X\otimes g).
\]
This is the condition in \cite[Definition~5.1]{DNRX}.
By \cite[Theorem~5.3]{DNRX}, $\Cat_W$ is faithfully $H$-graded,
and for each subgroup $L\leq H$ the category $(\Mod{W^L})_W$
identifies with the fusion subcategory supported on $L$. Explicitly,
\begin{equation}\label{eq:restriction}
 \Cat_W=\bigoplus_{g\in H}\Cat_W(g),\qquad
 (\Mod{W^L})_W\simeq\bigoplus_{g\in L}\Cat_W(g).
\end{equation}
All homogeneous components have the same Frobenius--Perron dimension.
Since $\Cat_W(1)=\Cat_W^0\simeq\Vects$, this dimension is one. Thus
each $\Cat_W(g)$ has a unique simple object up to isomorphism, and this
object is invertible.

Choose a representative $X_g$ in each degree, with $X_1=W$, and
choose isomorphisms $X_g\otimes_W X_h\to X_{gh}$ agreeing with the
unit constraints. The two identifications of a triple product with
$X_{ghk}$ differ, after applying the associativity isomorphism, by
a scalar $\alpha(g,h,k)$. The pentagon identity is the $3$-cocycle
identity for $\alpha$, and a change of the chosen isomorphisms
multiplies $\alpha$ by a coboundary. We have obtained
\[
            \Cat_W\simeq\Vects_H^\alpha,\qquad
            [\alpha]\in H^3(H,\Cx).
\]
Here $\Vects_H^\alpha$ is the category of finite dimensional
$H$-graded vector spaces with associator $\alpha$. We call
$[\alpha]$ the associator class of the action. By the description
of minimal modular extensions of $\Rep(H)$ in \cite[Section~3]{DNR},
we have braided equivalences over $\Rep(H)$
\begin{equation}\label{eq:center}
          \Cat\simeq\cZ(\Cat_W)\simeq\cZ(\Vects_H^\alpha).
\end{equation}
Here we identify $H^3(H,S^1)$ with $H^3(H,\Cx)$. Indeed,
$\Cx\cong S^1\times\mathbb R_{>0}$, and averaging over the finite
group $H$ shows that the higher cohomology of $H$ with coefficients
in $\mathbb R_{>0}\cong(\mathbb R,+)$ vanishes. By
\eqref{eq:restriction}, the associator class for a subgroup $L$ is
the restriction of $[\alpha]$ to $L$. Relabeling the simple objects
by a group isomorphism does not affect whether this class vanishes.

By \cite[Theorem~7.1(1)]{DNR}, associator classes add under tensor
products with the diagonal $H$-action. Thus the class of
$W^{\otimes s}$ is $s[\alpha]$, which vanishes if $s$ annihilates
$H^3(H,\Cx)$. These tensor products remain strongly rational and
holomorphic by \cite[Section~2(5) and Proposition~3.3]{DLM1} and
\cite[Theorem~4.5]{ABD}. 

\subsection{The second extension}
For a vertex operator algebra $B$ containing $U$ with the same
conformal vector put
\[
            \Aut(B,U)=\{\tau\in\Aut(B)\mid\tau U=U\}.
\]
We distinguish this group from the subgroup fixing $U$ pointwise.
The following proposition is the main result of this section.

\begin{prop}\label{prop:two}
Suppose that $H$ is a direct product of finite nonabelian simple
groups $H_j$ with $H^2(H_j,\C^\times)=0$ for each $j$. Assume also
that the associator class of the action of $H$ on $W$ is trivial.
Then $U=W^H$ has a strongly rational holomorphic extension $V$
with the following properties.
\begin{enumerate}
 \item The only irreducible $U$-module occurring in both $W$ and $V$
 is $U$, with multiplicity one in each.
 \item Restriction to $U$ induces isomorphisms
 \[
  \Aut(V,U)\xrightarrow{\ \sim\ }\Aut(U)
     \xleftarrow{\ \sim\ } N_{\Aut(W)}(H)/H .
 \]
\end{enumerate}
\end{prop}

We record the group-theoretic facts used in the proof. If $H$ is a
finite direct product of perfect groups $H_j$, restriction gives
\begin{equation}\label{eq:kunneth}
 H^i\Bigl(\prod_j H_j,\Cx\Bigr)\xrightarrow{\ \sim\ }
           \bigoplus_j H^i(H_j,\Cx),\qquad i=2,3 .
\end{equation}
Since each $H_j$ is perfect, $H_1(H_j,\Z)=0$. As $\Cx$ is divisible,
\eqref{eq:kunneth} follows from the K\"unneth formula and the universal
coefficient theorem \cite[Theorems~3B.6 and~3.2]{Hatcher}.

In particular, under the assumptions of Proposition~\ref{prop:two},
\begin{equation}\label{eq:schur}
           \Hom(H,\Cx)=1,\qquad H^2(H,\Cx)=0 .
\end{equation}

Since $[\alpha]=0$, we may choose a braided equivalence
$\Cat\simeq\cZ(\Vects_H)$ over $\Rep(H)$ in \eqref{eq:center}.
It identifies $\cE$ with the subcategory concentrated in group
degree $1$ and $W$ with the regular function algebra $R=\Fun$.
An object of $\cZ(\Vects_H)$ is an $H$-graded vector space
$D=\bigoplus_{g\in H}D_g$ with a left action of $H$ satisfying
$xD_g=D_{xgx^{-1}}$ for $x,g\in H$. We use the braiding convention of
\cite[Section~3]{DNR},
\begin{equation}\label{eq:braid}
      c_{D,E}(v_g\otimes w_h)=w_h\otimes h^{-1}v_g
       \qquad (v_g\in D_g,\ w_h\in E_h).
\end{equation}
The subscripts here indicate group degrees. In particular, $D_1$ is
an $H$-module. We write $\dim D$ for the dimension of the underlying
vector space. It equals $\FPdim D$ since ordinary dimension is a
positive dimension function on the fusion ring.

We will also use the results of Nikshych and Riepel \cite{NR}. Their
half-braiding has source $X\otimes D$, so we use its inverse. For
example, if $\vac_h$ spans the one-dimensional object of degree $h$,
their half-braiding and its inverse are given, respectively, by
\[
 \vac_h\otimes v_g\longmapsto hv_g\otimes\vac_h,\qquad
 v_g\otimes\vac_h\longmapsto\vac_h\otimes h^{-1}v_g.
\]
Thus our braiding is the reverse of theirs. A tensor functor
preserves $c_{D,E}$ for all $D,E$ if and only if it preserves
$c_{E,D}^{-1}$ for all $D,E$. Moreover, taking inverses commutes
with transport of the half-braiding by regrading.

\begin{lem}\label{lem:A}
In $\cZ(\Vects_H)$ the group algebra $A=\grp$ with the conjugation
action and its natural grading is a connected commutative separable
algebra with trivial twist. Moreover,
\[
       \Aut_{\Cat\text{-alg}}(A)=1,\qquad \Cat_A^0\simeq\Vects .
\]
\end{lem}

\begin{proof}
Write $A=\bigoplus_{g\in H}\C u_g$ with
$u_gu_h=u_{gh}$ and $x u_g=u_{xgx^{-1}}$ for $x\in H$. The unit
$u_1$ spans the homogeneous subspace of degree $1$, so that $A$ is
connected. If $m$ is the multiplication, then
\[
      m c_{A,A}(u_g\otimes u_h)
        =u_h u_{h^{-1}gh}=u_{gh}=m(u_g\otimes u_h).
\]
For separability define
\[
 s(u_g)=\frac{1}{|H|}\sum_{x\in H}u_x\otimes u_{x^{-1}g}.
\]
The map $s$ is $H$-equivariant, preserves degrees and satisfies
$ms=\id_A$. For $a,b\in H$, the substitution $y=ax$ gives
\[
 (u_a\otimes 1)s(u_g)(1\otimes u_b)
     =\frac{1}{|H|}\sum_{y\in H}u_y\otimes u_{y^{-1}agb}
     =s(u_{agb}).
\]
Thus $s$ is a bimodule map.

Every algebra automorphism of $A$ in $\Cat$ preserves the grading
and hence has the form $u_g\mapsto\lambda_g u_g$. Since
$\lambda_{gh}=\lambda_g\lambda_h$, the map $g\mapsto\lambda_g$ is a
linear character of $H$. Conversely, every linear character gives
such an automorphism, since it is constant on conjugacy classes.
By \eqref{eq:schur}, the only such character is the trivial one.
By naturality and the balancing identity, the twist satisfies
\[
 \theta_A m=m c_{A,A}^{\,2}(\theta_A\otimes\theta_A)
            =m(\theta_A\otimes\theta_A).
\]
Since $\theta_A$ also fixes the unit, it is an algebra automorphism of
$A$ and hence is the identity. Finally, the dimension formula for local
modules \cite[Section~3]{DNR} gives
\[
   \FPdim(\Cat_A^0)=\frac{\FPdim\Cat}{(\FPdim A)^2}
                 =\frac{|H|^2}{|H|^2}=1 .
\]
Thus the tensor unit is the only simple object of $\Cat_A^0$ up to
isomorphism, as desired.
\end{proof}

\subsection{Lifting automorphisms}
Let $\sigma\in\Aut(U)$. For $N\in\Mod{U}$, let $F_\sigma(N)$ be the
$U$-module on the same vector space with vertex operator
\[
       Y_{F_\sigma(N)}(u,z)=Y_N(\sigma^{-1}u,z),\qquad u\in U .
\]
On morphisms, $F_\sigma$ leaves the underlying linear maps unchanged.
The use of $\sigma^{-1}$ in the definition ensures that
$F_\sigma F_\tau=F_{\sigma\tau}$ for $\sigma,\tau\in\Aut(U)$.
We claim that $F_\sigma$ is a braided tensor autoequivalence of $\Cat$.
Indeed, an intertwining operator of type $\binom{N_3}{N_1\;N_2}$
also defines an intertwining operator of type
$\binom{F_\sigma(N_3)}{F_\sigma(N_1)\;F_\sigma(N_2)}$ with the same
formal series. To see this, replace $u$ by $\sigma^{-1}u$ in the
Jacobi identity and recall that $\sigma\omega=\omega$. The universal
property of the tensor product gives the tensor structure on
$F_\sigma$. This structure is compatible with associativity and
braiding because the products, iterates and skew symmetry of the
intertwining operators are unchanged. The unit isomorphism $U\to
F_\sigma(U)$ is $\sigma^{-1}$.

Let $\iota:U\to B$ be a conformal extension corresponding to a
commutative algebra object in $\Cat$. Transport by $F_\sigma$ leaves
the vertex operators on $B$ unchanged and replaces the embedding
$\iota$ by $\iota\sigma^{-1}$. By the
extension correspondence \cite[Theorem~3.2]{HKL}, an algebra
isomorphism $F_\sigma(B)\to B$ is precisely an automorphism $\tau$ of
$B$ with $\tau\iota\sigma^{-1}=\iota$. Equivalently,
$\tau\iota=\iota\sigma$. Thus $\sigma$ lifts if and only if the two
algebras are isomorphic. For $\sigma=1$ we obtain
\begin{equation}\label{eq:kernel}
 \ker\bigl(\Aut(B,U)\longrightarrow\Aut(U)\bigr)
                       =\Aut_{\Cat\text{-alg}}(B).
\end{equation}

\begin{lem}\label{lem:stable}
Let $F$ be a braided tensor autoequivalence of $\cZ(\Vects_H)$, with
$H$ as in Proposition~\ref{prop:two}. Then $F(R)\cong R$ and
$F(A)\cong A$ as algebra objects.
\end{lem}

\begin{proof}
Consider the induction homomorphism on isomorphism classes of
autoequivalences
\[
 \Delta:\Aut_{\otimes}(\Vects_H)\longrightarrow
          \Aut^{\mathrm{br}}(\cZ(\Vects_H)).
\]
Since $H^2(H,\Cx)=0$ by \eqref{eq:schur}, Proposition~4.1 of
Nikshych and Riepel \cite{NR} identifies $\Aut_{\otimes}(\Vects_H)$
with $\Aut(H)$ by regrading. Under this identification,
$\ker\Delta=\operatorname{Inn}(H)$ by \cite[Proposition~6.5]{NR}.
Thus $|\operatorname{Im}\Delta|=|\Out(H)|$.

An abelian normal subgroup of $H$ projects trivially to each
nonabelian simple factor and hence is trivial. By
\cite[Corollary~7.8]{NR} and \eqref{eq:schur},
$\Aut^{\mathrm{br}}(\cZ(\Vects_H))\cong\Out(H)$. Comparing orders
shows that $\Delta$ is surjective. Thus, up to a braided tensor
isomorphism, $F$ is induced by the regrading functor associated to some
$\varphi\in\Aut(H)$, with trivial tensor structure.

By \cite[Example~6.11, (23)]{NR} with trivial $2$-cocycle and the
convention in \eqref{eq:braid}, $F(D)_g=D_{\varphi^{-1}(g)}$, and
$x\in H$ acts on $F(D)$ as $\varphi^{-1}(x)$ acts on $D$. The maps
\[
 F(R)\longrightarrow R,\quad \delta_g\longmapsto\delta_{\varphi(g)},
 \qquad
 F(A)\longrightarrow A,\quad u_g\longmapsto u_{\varphi(g)}
\]
preserve the grading and intertwine the regular and conjugation
actions, respectively. They also preserve the units and products,
so both are algebra isomorphisms.
\end{proof}

\begin{proof}[Proof of Proposition~\ref{prop:two}]
By Lemma~\ref{lem:A} and \cite[Theorems~3.2 and~3.4]{HKL}, the algebra
$A$ gives a conformal extension $V$ of $U$ and an equivalence
\[
                  \Mod{V}\simeq\Cat_A^0 .
\]
Here a $V$-module $M$ is viewed as a $U$-module by restriction, and
its vertex operator $Y_M$ determines the left action
$\mu_M:A\otimes M\to M$ in $\Cat$.
In particular, $V$ corresponds to the regular left $A$-module, which
is the simple unit of $\Cat_A^0$. Hence $V$ is simple. The trivial
twist implies that the conformal weights of $V$ are integral. By the
positivity proved above and $\dim\Hom_{\Cat}(U,A)=1$, we have $V_n=0$
for $n<0$ and $V_0=\C\vac$. Since $\dim_{\Cat}A=|H|\neq 0$,
\cite[Theorem~1.2(1)]{Mc2} implies that $V$ is strongly rational.
It is holomorphic by Lemma~\ref{lem:A}. The object corresponding to $W$
is concentrated in group degree $1$, and the component of $A$ of group
degree $1$ is the trivial $H$-module $\C u_1$. Since $U$ occurs in $W$
with multiplicity one, this proves (1).

For each $\sigma\in\Aut(U)$, Lemma~\ref{lem:stable} gives
$F_\sigma(R)\cong R$ and $F_\sigma(A)\cong A$ as algebras.
Hence $\sigma$ lifts to both $W$ and $V$, and its lift to $V$ is
unique by \eqref{eq:kernel} and Lemma~\ref{lem:A}. The pointwise
stabilizer of $U$ in $\Aut(W)$ is $H$ by \eqref{eq:autW}
(see also \cite[Corollary~7.9]{DNRX} with ambient group $H$ and
subgroup $\{1\}$). Every element of $\Aut(W,U)$ therefore normalizes
$H$, and every element normalizing $H$ preserves $U=W^H$. Thus
$\Aut(W,U)=N_{\Aut(W)}(H)$, and restriction induces the isomorphisms
in~(2).
\end{proof}

\section{The vertex operator algebra associated to a graph}\label{sec:graph}

Let $\Gamma=(X,E)$ be as in Theorem~\ref{thm:graph}, and let $m=|E|$.
Write $\mathbb{V}=V^\natural$ for the moonshine vertex operator algebra.
Its full automorphism group $\M=\Aut(\mathbb{V})$ is the Monster, the
largest sporadic simple group. Recall that $\mathbb{V}$ is strongly
rational and holomorphic of central charge~$24$ and that
$\mathbb{V}_1=0$ \cite{FLM},
\cite[Theorem~2 and pp.~1--2]{Hohn},
\cite[Proposition~12.4 and Section~13]{DLM2}.

The Mathieu group $J=M_{11}$ is a sporadic simple group of order
$7920$. We use its action on the set $\Omega$ of $12$ left cosets
of a subgroup isomorphic to $\mathrm{PSL}_2(11)$. This action is
faithful and $3$-transitive, hence primitive \cite{AtlasJ}.
Both $\M$ and $J$ have trivial Schur multipliers, and $\Out(J)=1$
\cite{JT,AtlasJ,AtlasM}.
If $\beta\in\Omega$, the point stabilizer $J_\beta$ is a nontrivial
maximal subgroup of $J$. Its normalizer contains $J_\beta$ and cannot
be $J$ by simplicity. Thus $N_J(J_\beta)=J_\beta$.

\subsection{The group action}
For $e=\{x,y\}\in E$, let $\Omega^e$ be the set of maps $f:e\to\Omega$.
The group $J^e=\prod_{v\in e}J$ consists of maps $b:e\to J$ with
pointwise multiplication. We write $b_x=b(x)$ and $b_y=b(y)$
for the components of $b$ at the two endpoints.
We use $\Omega^e$ to index the tensor factors associated to $e$. This
description does not require an ordering of the endpoints of $e$. Set
\[
 I=\coprod_{e\in E}\Omega^e,\qquad
 P_e=\mathbb{V}^{\otimes\Omega^e},\qquad
 W=\mathbb{V}^{\otimes I}=\bigotimes_{e\in E}P_e .
\]
For $\pi\in\Sym(I)$, the left action on $W$ is given by
\[
 \pi\left(\bigotimes_{i\in I}v_i\right)
      =\bigotimes_{i\in I}v_{\pi^{-1}(i)} .
\]
Thus $\pi$ sends the copy of $\mathbb{V}$ in position $i$ to the copy in
position $\pi(i)$. For each edge $e$, we have $|\Omega^e|=144$ and
$c(P_e)=24\cdot 144=3456$. For $b\in J^e$ and $f\in\Omega^e$, define $b\cdot f$ by
$(b\cdot f)(x)=b_x\cdot f(x)$ and $(b\cdot f)(y)=b_y\cdot f(y)$. This action is transitive and
faithful. The induced action on $P_e$ commutes with the diagonal
action of $\M$, giving a group $K_e=\M\times J^e$ of automorphisms
of $P_e$.

Consider the homomorphism
\begin{equation}\label{eq:embedding}
 \begin{aligned}
    H=\M\times J^X&\longrightarrow F=\prod_{e\in E} K_e\leq\Aut(W),\\
      (a,(b_x)_{x\in X})&\longmapsto
                  \bigl((a,(b_x)_{x\in e})\bigr)_{e\in E}.
 \end{aligned}
\end{equation}
It is injective since each vertex is incident with an edge. We identify
$H$ with its image and set $U=W^H$. The projection of $H$ onto $K_e$
is surjective for each $e$. On a pair of disjoint edges the two
Monster entries must be equal, but the four $J$-entries can be chosen
independently. On a pair $\{x,y\},\{x,z\}$ the two entries at $x$
must also be equal. We will use this observation in
Lemma~\ref{lem:recover}.

\begin{lem}\label{lem:trivial}
The associator class of the action of $H$ on $W$ is trivial.
\end{lem}

\begin{proof}
By \eqref{eq:restriction} and \eqref{eq:kunneth}, it suffices to
consider the actions of $\M$ and the individual factors $J_x$ of $J^X$.
Let $[\alpha_{\M}]$ be the associator class of the action of $\M$
on $\mathbb{V}$. By the exponential sequence and
Lemma~\ref{lem:monster-exponent} in Appendix~\ref{app:monster},
\[
  H^3(\M,\Cx)\cong H^4(\M,\Z),\qquad 144[\alpha_{\M}]=0.
\]
Since $\M$ acts diagonally on the $144m$ copies of $\mathbb{V}$ in
$W$, the restriction of the associator class to $\M$ is
$144m[\alpha_{\M}]=0$ by \cite[Theorem~7.1(1)]{DNR}.

Fix $x\in X$ and put $d=\deg_\Gamma(x)$. Extend the action of $J_x$
to $S_{12}=\Sym(\Omega)$ by letting $S_{12}$ act on the
$x$-coordinate of each edge incident with $x$ and trivially on the
positions corresponding to all other edges. For each edge
$e=\{x,y\}$ incident with $x$ and each $\beta\in\Omega$, the set
$\{f\in\Omega^e\mid f(y)=\beta\}$ is a copy of the natural
$S_{12}$-set $\Omega$. Thus $I$ is the disjoint union of $12d$
copies of $\Omega$ and $144(m-d)$ fixed points. We may therefore
partition $I$ into twelve $S_{12}$-stable blocks, each consisting
of $d$ copies of $\Omega$ and $12(m-d)$ fixed points.

Put
\[
 B_x=(\mathbb{V}^{\otimes 12})^{\otimes d}
       \otimes\mathbb{V}^{\otimes 12(m-d)},
\]
where $S_{12}$ acts by the same permutation on the twelve tensor
factors in each of the $d$ copies of $\mathbb{V}^{\otimes 12}$
and trivially on the remaining factors. This action is faithful
since $d>0$. The above partition gives an $S_{12}$-equivariant
isomorphism
\[
             W\cong B_x^{\otimes 12},
\]
where $S_{12}$ acts diagonally on the twelve copies of $B_x$. By
\cite[Section~4.8]{EG},
\[
       H^3(S_{12},\Cx)\cong\Z/12\Z\oplus(\Z/2\Z)^2 .
\]
By the diagonal action argument in Section~\ref{sec:extensions}
with $s=12$, the associator class of the $S_{12}$-action on $W$
is trivial. Hence its restriction to $J_x$ is also trivial.
Since this holds for every $x\in X$, the lemma follows
from~\eqref{eq:kunneth}.
\end{proof}

By Lemma~\ref{lem:trivial} and Proposition~\ref{prop:two}, $U$ has a second
holomorphic extension $V$. We identify the two copies of $U$ via the
given embeddings into $W$ and $V$.

\subsection{Conformal weights of twisted modules}
We regard the conformal vector $\omega_e$ of $P_e$ as an element of $W$
by tensoring it with the vacuum in every other factor. Since $H$
preserves each $P_e$ and fixes $\omega_e$, we have $\omega_e\in U$.
Write
\[
       \omega=\sum_{e\in E}\omega_e,\qquad
       Y(\omega_e,z)=\sum_{n\in\Z}L^e(n)z^{-n-2},\qquad
       L(0)=\sum_{e\in E} L^e(0).
\]
Since $(\omega_e)_j\omega_f=0$ for $e\neq f$ and $j\geq 0$, the
commutator formula gives $[L^e(m),L^f(n)]=0$ for $e\neq f$ on every
$U$-module. The conformal vector $\omega$ is common to $W,U$
and $V$. For $h\in H$, let $h_e$ be its image in $K_e$. Write
$\delta(\Gamma)$ for the minimum degree of $\Gamma$.

\begin{lem}\label{lem:spectrum}
The operators $L^e(0)$, $e\in E$, are simultaneously diagonalizable
on $W(h)$ and have nonnegative eigenvalues. If $h_e\neq 1$, every
eigenvalue of $L^e(0)$ on $W(h)$ is at least $72$. If $h\neq 1$,
then $h_e\neq 1$ for at least $\delta(\Gamma)$ distinct edges and
$h_{W(h)}\geq 72\delta(\Gamma)\geq 216$.
\end{lem}

\begin{proof}
Write $h=(a,(b_x)_{x\in X})$. For $e=\{x,y\}$, let $\pi_e$ be the
permutation of $\Omega^e$ induced by $b_x$ and $b_y$. Let $C$ be a
cycle of $\pi_e$ of length $\ell$, possibly $\ell=1$. On the factors
indexed by $C$, the automorphism $h_e$ acts as $a^{\otimes\ell}C$.
After one circuit of $C$, the action on each copy of $\mathbb{V}$
is $a^\ell$. By \cite[Theorem~7.4]{BDM}, the corresponding
irreducible twisted module has underlying vector space
$\mathbb{V}(a^\ell)$. Taking the tensor product over all cycles
of $\pi_e$ and all edges $e$ gives an irreducible $h$-twisted
$W$-module \cite[Theorem~7.10(1)]{BDM}, which is therefore
isomorphic to $W(h)$.

We now compute the degree operator. Let $\omega_{\mathbb{V}}$ be
the conformal vector of $\mathbb{V}$ and let $L_{\mathbb{V}(a^\ell)}(n)$ be its modes
on $\mathbb{V}(a^\ell)$. Since $a\omega_{\mathbb{V}}=\omega_{\mathbb{V}}$, the coefficient of
$z^{-2}$ in the field for the first copy of $\omega_{\mathbb{V}}$ is
\[
       \frac{1}{\ell^2}L_{\mathbb{V}(a^\ell)}(0)
           +\frac{(\ell^2-1)c(\mathbb{V})}{24\ell^2}\,\id
\]
by \cite[(3.6) and (7.5)--(7.6)]{BDM}. Changing the branch of
$z^{1/\ell}$ does not change this coefficient. Adding the contributions
from the $\ell$ positions on $C$ gives
\[
      L^C(0)=\frac{1}{\ell}L_{\mathbb{V}(a^\ell)}(0)
               +\frac{(\ell^2-1)c(\mathbb{V})}{24\ell}\,\id .
\]
Since $L^e(0)=\sum_{C\text{ of }\pi_e}L^C(0)$ and the operators
$L^C(0)$ act on separate tensor factors, the $L^e(0)$ are
simultaneously diagonalizable. As $c(\mathbb{V})=24$, the lowest
eigenvalue of $L^e(0)$ is
\begin{equation}\label{eq:cycles}
       \rho_e(h)=\sum_{C\text{ of }\pi_e}
          \left(|C|-\frac{1}{|C|}
                  +\frac{h_{\mathbb{V}(a^{|C|})}}{|C|}\right)
\end{equation}
where $h_{\mathbb{V}(a^{|C|})}$ is the lowest weight of $\mathbb{V}(a^{|C|})$.
Each summand in \eqref{eq:cycles} is nonnegative by
\eqref{eq:positive} applied to $\mathbb{V}$.

Suppose that $\pi_e\neq 1$. By symmetry we may assume that $b_x\neq 1$.
In the action of $M_{11}$ on $12$ points every nonidentity element
fixes at most four points \cite{AtlasJ}. Thus $b_x$ moves at least
eight elements of $\Omega$. For each such element $\beta$, all $12$
maps $f\in\Omega^e$ with $f(x)=\beta$ are moved by $\pi_e$, whatever
the value of $f(y)$. Hence $\pi_e$ moves at least $8\cdot 12=96$
elements of $\Omega^e$. Since these are precisely the elements in
cycles of length at least two, we have
\[
       \sum_{\substack{C\text{ of }\pi_e\\ |C|\geq 2}} |C|\geq 96.
\]
For $\ell\geq 2$
we have $\ell-\ell^{-1}=\ell(1-\ell^{-2})\geq 3\ell/4$. Hence
\[
        \rho_e(h)\ \geq\ \frac34
          \sum_{\substack{C\text{ of }\pi_e\\ |C|\geq 2}} |C|
          \ \geq\ \frac34\cdot 96=72.
\]
Suppose next that $\pi_e=1$ and $a\neq 1$. There are $144$ cycles of
length one. By the proof of \cite[Theorem~2.2.9]{Car} we have
$h_{\mathbb{V}(a)}\geq 1$ if $a$ is non-Fricke and
$h_{\mathbb{V}(a)}=1-1/N$ for a level $N>1$ if $a$ is Fricke. In either case,
$\rho_e(h)=144h_{\mathbb{V}(a)}\geq 72$.

Finally, suppose that $h=(a,(b_x)_{x\in X})\neq 1$.
If $a\neq 1$, then $h_e\neq 1$ for every $e\in E$.
Otherwise, $b_x\neq 1$ for some $x\in X$, and hence
$h_e\neq 1$ for every edge $e$ incident with $x$.
In either case, at least $\delta(\Gamma)$ edges satisfy $h_e\neq 1$.
Summing the lower bounds for $L^e(0)$ over all edges gives
$h_{W(h)}\geq 72\delta(\Gamma)\geq 216$.
\end{proof}

\subsection{The fixed-point subalgebra inside the extension}
Recall that $U=W^H$. As a $U$-module, $V$ is a direct sum of irreducible modules. By
Proposition~\ref{prop:two}(1) and \eqref{eq:occurrence}, each summand
$N$ other than $U$ is isomorphic to a submodule of some $W(h)$ with
$h\neq 1$. Such an embedding intertwines every $L^e(j)$ because
$\omega_e\in U$. By Lemma~\ref{lem:spectrum},
$h_N\geq h_{W(h)}\geq 72\delta(\Gamma)\geq 216$. Thus
\begin{equation}\label{eq:low}
             V_n=U_n\qquad(0\leq n<72\delta(\Gamma)).
\end{equation}
Since $\mathbb{V}_1=0$, we have $W_1=0$, and $W_2$ is the direct sum
of $144m$ copies of $\mathbb{V}_2$. By \cite[Section~1.3]{Matsuo},
$\mathbb{V}_2^\M=\C\omega_{\mathbb{V}}$. Thus the subspace of $W_2$
fixed by the diagonal action of $\M$ is spanned by the conformal
vectors of the individual tensor factors. Since $J^X$ acts
transitively on each $\Omega^e$, the sum $\omega_e$ of the conformal
vectors in that orbit spans the corresponding invariant line.
Together with \eqref{eq:low}, this gives
\begin{equation}\label{eq:edges}
  V_1=0,\qquad V_2=(W_2)^H=\bigoplus_{e\in E}\C\omega_e,\qquad
  (\omega_e)_1\omega_f=2\delta_{e,f}\omega_e .
\end{equation}
In the basis $p_e=\omega_e/2$, the multiplication is
$p_ep_f=\delta_{e,f}p_e$. An element $\sum_e\lambda_e p_e$ is an
idempotent exactly when $\lambda_e^2=\lambda_e$ for all $e$. Hence
the primitive idempotents are precisely the $p_e$, and every
automorphism of $V$ permutes the $\omega_e$.

For $S\subseteq E$, let $\pr_S:F\to\prod_{e\in S}K_e$ be the projection.
Put $P_S=\bigotimes_{e\in S}P_e$ and regard $P_S$ as a subspace of
$W$ by tensoring with the vacuum outside $S$. We set
\[
                V[S]=\bigcap_{e\notin S}\ker_V L^e(0).
\]
We claim that
\[
 \ker_V L^e(0)=\operatorname{Com}_V\bigl(\operatorname{Vir}(\omega_e)\bigr).
\]
Indeed, each irreducible $U$-summand of $V$ embeds in some $W(h)$,
where we take $h=1$ for $U$ itself. If $h_e\neq 1$, the kernel of
$L^e(0)$ on $W(h)$ is zero by Lemma~\ref{lem:spectrum}. If $h_e=1$,
the factor at $e$ is the untwisted module $P_e$. Its weight-zero
subspace is the vacuum line, which is annihilated by all $L^e(j)$ for
$j\geq-1$. Since the embeddings intertwine these operators, every
vector in $\ker_V L^e(0)$ is annihilated by all $L^e(j)$ for
$j\geq-1$. This is precisely the commutant condition, since
$\omega_e$ generates $\operatorname{Vir}(\omega_e)$.
For completeness, we verify the subalgebra assertion directly
(cf.\ \cite[Theorem~5.1]{FZ}). If $u,v\in V[S]$ and $e\notin S$,
the commutator formula gives, for $j\geq-1$,
\[
 [L^e(j),Y(u,z)]=\sum_{i=0}^{j+1}\binom{j+1}{i}z^{j+1-i}
                    Y(L^e(i-1)u,z)=0.
\]
Thus every coefficient of $Y(u,z)v$ belongs to $V[S]$. The vacuum
and $\sum_{e\in S}\omega_e$ lie in $V[S]$ since the Virasoro
algebras for distinct edges commute. The modes of this sum satisfy
the Virasoro relations, and its translation and grading operators
agree on $V[S]$ with $L(-1)$ and $L(0)$, respectively. Thus
$\sum_{e\in S}\omega_e$ is the conformal vector of $V[S]$. In
particular, taking $S=E\setminus\{e\}$ shows that the conformal
vector of $\ker_V L^e(0)$ is $\omega-\omega_e$.

Equation~\eqref{eq:low} identifies the low-weight subspaces of $V$ and
$U$. To recover $U$ in all weights, we use the lower bounds for the
individual operators $L^e(0)$ in Lemma~\ref{lem:spectrum}.

\begin{lem}\label{lem:recover}
If $1\leq |S|\leq 2$, then $V[S]=P_S^{\pr_S( H)}$ inside $U$.
Moreover,
\begin{equation}\label{eq:recover}
                 U=\big\langle V[S]\mid 1\leq |S|\leq 2\big\rangle .
\end{equation}
In particular, $U$ is invariant under $\Aut(V)$.
\end{lem}

\begin{proof}
Fix $S\subseteq E$ with $1\leq |S|\leq 2$. We first show that
$V[S]\subseteq U$. Since $\omega_e\in U$ for every $e\in E$,
each $L^e(0)$ preserves every $U$-submodule of $V$. We may therefore
compute the common kernel defining $V[S]$ on each irreducible
$U$-summand of $V$ separately. Let $N$ be such a summand other
than $U$. As above, $N$ embeds as a $U$-module into $W(h)$ for
some $h\neq 1$. By Lemma~\ref{lem:spectrum}, at least three edges
$e$ satisfy $h_e\neq 1$, so one of them lies outside $S$. For this
edge, every eigenvalue of $L^e(0)$ on $W(h)$ is at least $72$.
Thus $\ker_N L^e(0)=0$, and $N$ contributes nothing to $V[S]$.
This proves the inclusion.

Since $U=W^H$ is a common vertex operator subalgebra of $V$ and $W$
and $\omega_e\in U$, the operators $L^e(0)$ on $V$ and $W$ agree
on $U$ for every $e\in E$. Thus the inclusion $V[S]\subseteq U$ gives
\[
 V[S]=\bigcap_{e\notin S}\ker_U L^e(0)
     =U\cap\left(\bigcap_{e\notin S}\ker_W L^e(0)\right).
\]
In the tensor product decomposition $W=\bigotimes_{e\in E}P_e$,
$L^e(0)$ acts as the grading operator on the factor $P_e$.
Since $(P_e)_0=\C\vac$, it follows that
\[
 \bigcap_{e\notin S}\ker_W L^e(0)=P_S.
\]
Consequently,
\[
 V[S]=W^H\cap P_S=P_S^{\pr_S( H)},
\]
where the last equality follows because $H$ acts on $P_S$
through $\pr_S H$.

To prove \eqref{eq:recover}, let $D$ be the vertex subalgebra of $V$
generated by the $V[S]$ with $1\leq |S|\leq 2$. By the first assertion,
$D\subseteq U$, so we may regard $D$ as a vertex subalgebra of $W$.
For each edge $e$, the projection of $H$ onto $K_e$ is surjective.
Hence $V[\{e\}]=P_e^{K_e}$. The $(-1)$-product of vectors supported
on disjoint sets of edges is their tensor product, with the vacuum
on the remaining factors. It follows that
\[
       W^F=\bigotimes_{e\in E}P_e^{K_e}
          =\bigotimes_{e\in E}V[\{e\}]\subseteq D.
\]

Now let $S=\{e,f\}$ be a pair of distinct edges and set
$F_S=\pr_S^{-1}(\pr_S (H))$. Since the components outside $S$ are
unrestricted, $F_S=(\pr_S (H))\times\prod_{t\notin S}K_t$ under the
natural identification of the factors. Thus
\[
   W^{F_S}=P_S^{\pr_S (H)}\otimes\bigotimes_{t\notin S}P_t^{K_t}
          =V[S]\otimes\bigotimes_{t\notin S}V[\{t\}]\subseteq D.
\]

We claim that
\[
                 H=\bigcap_{|S|=2}F_S.
\]
Clearly $H\subseteq F_S$ for every pair $S$. Conversely, let
\[
 g=\bigl(a_e,(b_{e,x})_{x\in e}\bigr)_{e\in E}
 \in\bigcap_{|S|=2}F_S.
\]
For any two distinct edges $e,f\in E$, the definition of
$F_{\{e,f\}}$ gives
\[
 \pr_{\{e,f\}}(g)\in\pr_{\{e,f\}}(H).
\]
Thus there is an element of $H$ whose components at $e$ and $f$
coincide with those of $g$. By \eqref{eq:embedding}, we obtain
\[
       a_e=a_f,\qquad b_{e,x}=b_{f,x}\quad(x\in e\cap f).
\]
Since $e$ and $f$ are arbitrary, all the $a_e$ are equal to a
single element $a\in\M$. Similarly, for each vertex $x\in X$,
the value of $b_{e,x}$ is independent of the choice of an edge
$e$ containing $x$. Denote this common value by $b_x$. Then $g$
is the image of $(a,(b_x)_{x\in X})\in\M\times J^X$ under
\eqref{eq:embedding}. Hence $g\in H$, proving the claim.

The Galois correspondence for $W^F\subseteq W$ reverses inclusions
\cite[Theorem~1]{HMT}, \cite[Theorem~5.6]{DRY}. Thus the smallest
vertex operator subalgebra containing all the $W^{F_S}$ corresponds
to the largest subgroup of $F$ contained in every $F_S$, namely
their intersection. Consequently,
\[
   U=W^H=W^{\bigcap_{|S|=2}F_S}
     =\big\langle W^{F_S}\mid |S|=2\big\rangle
     \subseteq D\subseteq U.
\]
This proves \eqref{eq:recover}.

Finally, each $\tau\in\Aut(V)$ permutes the $\omega_e$. Write
$\tau\omega_e=\omega_{\pi(e)}$ for the induced permutation $\pi$
of $E$. Then $\tau L^e(0)\tau^{-1}=L^{\pi(e)}(0)$, so
$\tau V[S]=V[\pi(S)]$. Since $|\pi(S)|=|S|$, $\tau$ permutes the
generating subspaces in \eqref{eq:recover}. Hence $\tau U=U$.
\end{proof}

\subsection{The normalizer of \texorpdfstring{$H$}{H}}
We now compute the group in Proposition~\ref{prop:two}(2).

\begin{lem}\label{lem:normalizer}
There is a natural isomorphism
\[
                    N_{\Aut(W)}(H)/H\cong\Aut(\Gamma).
\]
\end{lem}

\begin{proof}
We first show that
\begin{equation}\label{eq:wreath}
                 \Aut(W)=\M^I\rtimes\Sym(I),
\end{equation}
where $\Sym(I)$ is the symmetric group on $I$. The inclusion of the
right-hand side is clear. Denote by $\mathbb{V}^{(i)}$ the $i$-th copy of $\mathbb{V}$
and by $\omega_i$ its conformal vector. For $u\in W_2$ denote by
$R_u$ multiplication by $u$ on $W_2$. Let $(\,\cdot\,|\,\cdot\,)$ be
the invariant bilinear form on $W$ normalized by $(\vac|\vac)=1$.
It is the tensor product of the normalized forms on the factors.
The summands in $W_2=\bigoplus_{i\in I}\mathbb{V}^{(i)}_2$ are mutually
orthogonal, and the product of different summands is zero. Applying
Norton's trace formula \cite[Corollary~4.1]{Matsuo} to each summand
gives
\begin{equation}\label{eq:norton}
 \tr_{W_2}(R_uR_v)-4620(u|v)
               =5084\sum_{i\in I}(u|\omega_i)(v|\omega_i).
\end{equation}
Let $B$ denote the bilinear form on the left-hand side of
\eqref{eq:norton}. The uniqueness of the normalized invariant form
and the identity $R_{\tau u}=\tau R_u\tau^{-1}$ imply that $B$ is
invariant under $\Aut(W)$. Set $D_0=\bigoplus_{i\in I}\C\omega_i$.
If $u\in D_0^\perp$, then $(u|\omega_i)=0$ for every $i\in I$, so
\eqref{eq:norton} gives $B(u,v)=0$ for all $v\in W_2$. Thus
$D_0^\perp\subseteq\operatorname{rad} B$. Conversely, if
$u\in\operatorname{rad} B$, then taking $v=\omega_j$ in
\eqref{eq:norton} and using $(\omega_i|\omega_j)=12\delta_{i,j}$
gives
\[
  0=B(u,\omega_j)=5084\cdot 12(u|\omega_j)\qquad(j\in I).
\]
Hence $u\in D_0^\perp$, proving that $\operatorname{rad} B=D_0^\perp$.
Since $B$ is invariant under $\Aut(W)$, so is its radical.
The form $(\,\cdot\,|\,\cdot\,)$ is invariant and nondegenerate on
$W_2$, so $D_0=(D_0^\perp)^\perp$ is also invariant under $\Aut(W)$.

The primitive idempotents of $D_0$ are the $\omega_i/2$. Thus every
automorphism permutes the $\omega_i$. The corresponding tensor
factors are recovered from them by
\[
    \mathbb{V}^{(i)}=\bigcap_{j\in I\setminus\{i\}}\ker_W(\omega_j)_1,
\]
since the weight-zero subspace of every other factor is its vacuum
line. Composing the given automorphism with a suitable permutation
of the tensor factors, we obtain an automorphism that stabilizes
each $\mathbb{V}^{(i)}$ and restricts to an element of $\M$ on that
factor. These restrictions determine the automorphism on $W$.
This proves \eqref{eq:wreath}.

Write $Q=\prod_{x\in X}J_x\leq\Sym(I)$ and denote by $\Delta\M$ the
diagonal subgroup of $\M^I$. Then $H=\Delta\M\times Q$. Since $\M^I$
is normal in $\Aut(W)$, every element $((a_i)_{i\in I},\pi)$
normalizing $H$ normalizes $H\cap\M^I=\Delta\M$. Permutations of
$I$ centralize $\Delta\M$. We obtain
\[
                a_i a a_i^{-1}=a_j a a_j^{-1}
                   \qquad(a\in\M,\ i,j\in I).
\]
Thus $a_j^{-1}a_i\in Z(\M)=1$, so the entry in $\M^I$ belongs to
$\Delta\M$. It follows that
\begin{equation}\label{eq:permnormal}
 N_{\Aut(W)}(H)=\Delta\M\times N_{\Sym(I)}(Q),\qquad
 N_{\Aut(W)}(H)/H\cong N_{\Sym(I)}(Q)/Q .
\end{equation}

It remains to compute the latter quotient. The factors $J_x$ are the
minimal nontrivial normal subgroups of $Q$. Indeed, if a normal
subgroup has nontrivial projection to $J_x$, its commutator with
$J_x$ is a nontrivial normal subgroup of $J_x$ and so equals $J_x$.
Consequently, $\pi\in N_{\Sym(I)}(Q)$ induces a permutation $\sigma$
of $X$ by $\pi J_x\pi^{-1}=J_{\sigma(x)}$. The $Q$-orbits on $I$
are precisely the $\Omega^e$. The factors acting nontrivially on
$\Omega^{\{x,y\}}$ are exactly $J_x,J_y$. If $\pi$ sends this orbit to
$\Omega^f$, then $f=\{\sigma(x),\sigma(y)\}$. We have obtained a
homomorphism
\[
                 N_{\Sym(I)}(Q)\longrightarrow\Aut(\Gamma).
\]
It is onto. For $\sigma\in\Aut(\Gamma)$ define $\widehat\sigma$ by
\begin{equation}\label{eq:graphlift}
 \widehat\sigma:\Omega^e\longrightarrow\Omega^{\sigma(e)},\qquad
             f\longmapsto f\circ(\sigma|_e)^{-1}.
\end{equation}
For $j\in J$ and $x\in X$, let $j_x$ denote the element of $J_x$
corresponding to $j$. Since $(\widehat\sigma f)(\sigma(x))=f(x)$
for $f\in\Omega^e$ and $x\in e$, we have
$\widehat\sigma j_x\widehat\sigma^{-1}=j_{\sigma(x)}$. Thus
$\widehat\sigma$ normalizes $Q$ and maps to $\sigma$ under the
above homomorphism.

Clearly $Q$ lies in the kernel. Conversely, let $\pi$ be in the
kernel. Then $\pi$ normalizes each $J_x$ and preserves each orbit
$\Omega^e$. Since $\Out(J)=1$, for each $x\in X$ there exists
$b_x\in J_x$ such that $\pi u\pi^{-1}=b_xub_x^{-1}$ for all
$u\in J_x$. Let $b=\prod_{x\in X}b_x\in Q$ and define
$\tau=b^{-1}\pi\in\Sym(I)$. Since the distinct factors $J_x$
commute, $\tau$ centralizes $Q$. Thus
$\tau(gf)=g\tau(f)$ for all $g\in Q$ and $f\in I$. In particular,
$Q_{\tau(f)}=Q_f$.

For $f\in\Omega^{\{x,y\}}$, we have
\[
       Q_f=(J_x)_{f(x)}\times(J_y)_{f(y)}
                         \times\prod_{z\notin\{x,y\}} J_z .
\]
Here $(J_x)_{f(x)}$ denotes the stabilizer of $f(x)\in\Omega$ in
$J_x$, and similarly for $y$. Each factor is self-normalizing in
the corresponding $J_z$, so $N_Q(Q_f)=Q_f$. Since $\tau$ preserves
each $Q$-orbit, we may write $\tau(f)=qf$ for some $q\in Q$. Hence
\[
             Q_f=Q_{\tau(f)}=Q_{qf}=qQ_fq^{-1}.
\]
Thus $q\in N_Q(Q_f)=Q_f$, so $\tau(f)=f$ for every $f\in I$. It follows
that $\tau=1$ and $\pi=b\in Q$. Hence the kernel is $Q$, and the result
follows from \eqref{eq:permnormal}.
\end{proof}

\begin{proof}[Proof of Theorem~\ref{thm:graph}]
By Lemma~\ref{lem:recover}, $\Aut(V)=\Aut(V,U)$. Hence
Proposition~\ref{prop:two} and Lemma~\ref{lem:normalizer} give
\[
       \Aut(V)\cong\Aut(U)\cong N_{\Aut(W)}(H)/H\cong\Aut(\Gamma).
\]
More explicitly, $\widehat\sigma$ in \eqref{eq:graphlift} restricts
to an automorphism of $U$ which has a unique lift to $V$.
Since $\omega_e\in U$, this lift takes $\omega_e$ to
$\omega_{\sigma(e)}$. The isomorphism is independent of the choice of
a representative modulo $H$ since $H$ acts trivially on $U$.
The Virasoro vectors are mutually orthogonal already in $W$ and their
products are unchanged in $V$. The other assertions follow from
\eqref{eq:edges} and $c(V)=c(U)=c(W)=3456m$.
\end{proof}

\subsection{Recovering the graph from weights two and four}

\begin{prop}\label{prop:reconstruction}
Let $V$ be the vertex operator algebra constructed above from
$\Gamma$. The algebra structure on $V_2$, together with the linear
map $V_2\to\End(V_4)$ given by $u\mapsto u_1|_{V_4}$, determines
$\Gamma$ up to isomorphism. In particular, nonisomorphic graphs
give nonisomorphic vertex operator algebras.
\end{prop}

\begin{proof}
By \eqref{eq:edges}, the primitive idempotents of $V_2$ are precisely
$p_e=\omega_e/2$ for $e\in E$. Thus we recover the edge set and the
operators $L^e(0)=2(p_e)_1$ on $V_4$. For distinct edges $e,f$ put
\[
  D(e,f)=\{v\in V_4\mid L^e(0)v=L^f(0)v=2v\}.
\]
By \eqref{eq:low}, $V_4=U_4$, so we may compute $D(e,f)$ inside $W^H$.
Since the weights in the tensor factors are nonnegative and sum to
four, the factors at $e$ and $f$ have weight two and all other factors
lie in their vacuum lines. As $\mathbb{V}_1=0$, we have
$(P_e)_2\cong\mathbb{V}_2\otimes\C[\Omega^e]$, where $\C[\Omega^e]$
is the permutation module on the tensor positions. The Monster acts
diagonally on the two copies of $\mathbb{V}_2$, and $J^X$ acts on
the positions. Hence
\[
 D(e,f)\cong (\mathbb{V}_2\otimes\mathbb{V}_2)^{\M}
              \otimes\C[\Omega^e\times\Omega^f]^{J^X}.
\]
Put $d=\dim(\mathbb{V}_2\otimes\mathbb{V}_2)^{\M}$. This number is
positive since $\omega_{\mathbb{V}}\otimes\omega_{\mathbb{V}}$ is invariant.

If $e$ and $f$ are disjoint, the four vertex groups act independently,
so $J^X$ is transitive on $\Omega^e\times\Omega^f$. If $e\cap f=\{x\}$,
the same group $J_x$ acts on the two coordinates at $x$. By double
transitivity there are exactly two orbits, according as the two
values at $x$ are equal or distinct. The remaining two coordinates
can be moved independently. Taking orbit sums gives
\[
 \dim D(e,f)=\begin{cases}
     d  & \text{if }e\cap f=\varnothing,\\
     2d & \text{if }e\cap f\neq\varnothing.
 \end{cases}
\]
Since $\Gamma$ has minimum degree at least three, it has a pair of
edges with a common vertex. Thus two distinct edges $e$ and $f$ meet if
and only if $\dim D(e,f)$ is maximal. This determines the line graph
$L(\Gamma)$, whose vertices are the edges of $\Gamma$ and whose
adjacency relation is given by intersection.

Since $\Gamma$ has no isolated vertices, the connected components of
$L(\Gamma)$ are the line graphs of the connected components of $\Gamma$.
By Whitney's theorem \cite{Whitney}, a connected simple graph is
determined up to isomorphism by its line graph, with the sole ambiguity
between $K_3$ and $K_{1,3}$. Neither can be a component of $\Gamma$
since the minimum degree is at least three. Thus we recover each
component, and hence $\Gamma$, up to isomorphism.
\end{proof}

\section{Finite groups and examples}\label{sec:groups}

We first make a simple observation. If every vertex of a finite simple
graph is incident with at least two edges, the action of the
automorphism group on the edge set is faithful. Indeed, if $e$ and $f$
are distinct edges incident with $x$, then $\{x\}=e\cap f$. An
automorphism fixing each edge setwise fixes $x$. In particular, the
action of $\Aut(V)$ on $V_2$ in Theorem~\ref{thm:graph} is faithful.

\subsection{A graph for a given group}
We construct a graph whose edges record right multiplication by a set
of generators of $G$. We will show that every automorphism of the graph
is induced by a left translation in $G$. We also count the edges to
determine the central charge.

\begin{proof}[Proof of Corollary~\ref{cor:bound}]
Set $n=|G|$ and $k=\max\{2,d(G)\}$. Assume first that $n\geq 3$.
Choose generators $s_1,\ldots,s_k$ of $G$, using the identity to
complete the list if necessary. Start with a path
\[
                     a\,\text{---}\, b\,\text{---}\, c_1
                       \,\text{---}\,\cdots\,\text{---}\, c_k .
\]
For each $g\in G$ introduce $k+2$ distinct vertices
$A_g,B_g,C_{1,g},\ldots,C_{k,g}$. In addition to the edges of the
path take the edges
\begin{equation}\label{eq:gedges}
 \begin{array}{lll}
       a A_g, & b B_g, & c_i C_{i,g},\\
       A_g B_g, & A_g C_{i,g}, & C_{i,g} B_{g s_i}
 \end{array}
    \qquad(g\in G,\ 1\leq i\leq k).
\end{equation}
Here $uv$ denotes the unordered pair $\{u,v\}$, and each edge is
counted once. In particular, $A_gB_g$ is a single edge for each $g$.
The auxiliary vertex $C_{i,g}$ records both the generator $s_i$ and
the passage from $g$ to $gs_i$.

We claim that the path is fixed pointwise by any automorphism.
The neighbors of $A_g$ are $a,B_g$ and the $C_{i,g}$. The neighbors
of $B_g$ are $b,A_g$ and the $C_{i,gs_i^{-1}}$. It follows that
\[
  \deg A_g=\deg B_g=k+2,\qquad \deg C_{i,g}=3 .
\]
The endpoints of the path have degree $n+1$ and the internal
vertices have degree $n+2$. Suppose that $n\geq 4$. Each time we
adjoin a generator outside the subgroup generated so far, the order
of the subgroup at least doubles. Hence
$d(G)\leq\lfloor\log_2 n\rfloor\leq n-2$ and $k\leq n-2$.
It follows that the vertices of degree at least $n+1$ induce
precisely the given path. The neighbors of $a$ outside the path
have degree $k+2$, while those of $c_k$ outside the path have
degree $3$. Thus every automorphism fixes the two endpoints and
hence the entire path pointwise.

For $n=3$, we have $k=2$. The only vertices of degree five are $b$
and $c_1$. Of these, only $c_1$ is adjacent to a vertex of degree
three. Hence every automorphism fixes both $b$ and $c_1$. The neighbors of $b$ of degree four
are $a$ and the $B_g$. Each $B_g$ has a neighbor of degree three and
$a$ has none. Finally, $c_2$ is the only neighbor of $c_1$ of degree
four. This proves the claim for $n=3$ as well.

The sets of neighbors of $a$, $b$ and $c_i$ outside the path are
therefore invariant under every automorphism. These sets are
$\{A_g\}$, $\{B_g\}$ and $\{C_{i,g}\}$, respectively, with $g\in G$.
Let $f$ be the permutation of $G$ defined by the action of a given
automorphism on the vertices $A_g$, so that $A_g$ maps to $A_{f(g)}$.
Since
$A_g$ has a unique neighbor in each of the other sets, we have
\[
            B_g\longmapsto B_{f(g)},\qquad
            C_{i,g}\longmapsto C_{i,f(g)} .
\]
The edge $C_{i,g}B_{gs_i}$ implies
\[
                  f(gs_i)=f(g)s_i\quad(1\leq i\leq k).
\]
Replacing $g$ by $gs_i^{-1}$ gives the same relation for $s_i^{-1}$.
Applying these relations successively to a word in the generators and
their inverses gives $f(g)=f(1)g$ for every $g$. Conversely, each
left translation on the subscripts preserves all edges in
\eqref{eq:gedges} and extends by the identity on the path. Thus the
automorphism group is isomorphic to $G$.

The graph has minimum degree three. The path has $k+1$ edges. For
each $g$ the first row of \eqref{eq:gedges} contributes $k+2$ edges
and the second contributes $1+2k$ edges. Consequently,
\begin{equation}\label{eq:count}
                |E|=k+1+n(k+2)+n(1+2k)=(3n+1)(k+1).
\end{equation}

If $n=2$, take the complement of the path on six vertices. A graph
and its complement have the same automorphisms, and the only
nonidentity automorphism of the path is reversal. The complement has
minimum degree $5-2=3$ and $\binom62-5=10$ edges.

If $n=1$, take the graph on $\{1,\ldots,7\}$ with the twelve edges
\[
       12,\ 13,\ 14,\ 24,\ 25,\ 26,\ 34,\ 37,\ 45,\ 47,\ 56,\ 67 .
\]
The vertices $4$ and $2$ are the unique vertices of degrees five and
four, respectively, so every automorphism fixes them. Of the remaining
vertices, only $6$ is not adjacent to $4$. Denoting the set of
neighbors of $v$ by $N(v)$, we have
\[
\begin{array}{c|cccc}
 v&1&3&5&7\\ \hline
 N(v)\cap\{2,6\}&\{2\}&\varnothing&\{2,6\}&\{6\}.
\end{array}
\]
Thus each of the remaining vertices is fixed. The minimum degree is
three, and the graph has trivial automorphism group.

For $n=2$ and $n=1$, the central charges are therefore $34560$ and
$41472$, respectively. Both satisfy the bound in the corollary.
For $n\geq 3$, the bound follows from \eqref{eq:count} and
Theorem~\ref{thm:graph}. In each case the action on the edges is faithful.
\end{proof}

\begin{proof}[Proof of Theorem~\ref{thm:group}]
Let $\Delta$ be the graph constructed in the proof of
Corollary~\ref{cor:bound}. Put $t=|V(\Delta)|$ and $m_0=|E(\Delta)|$.
We will adjoin a connected component with trivial automorphism group
and exactly $m-m_0$ edges.

For $n\geq 8$ and $s\in\{1,2,3\}$, let $T_{n,s}$ be the graph obtained
from the path $v_1,\ldots,v_n$ by adjoining two nonadjacent vertices
$a$ and $b$. Join $a$ to every vertex of the path and $b$ to every
vertex of the path except $v_2,\ldots,v_{s+1}$. Each path vertex has
degree three or four, whereas $a$ and $b$ have distinct degrees $n$
and $n-s$, both at least five. Thus every automorphism fixes $a$ and
$b$ and restricts to an automorphism of the path. Reversal of the path
interchanges $v_2$ and $v_{n-1}$, of which only the latter is adjacent
to $b$. Hence $\Aut(T_{n,s})=1$.

Set $n_0=\max\{8,t-1\}$. For each $n\geq n_0$ the three values of
\[
   |E(T_{n,s})|=(n-1)+n+(n-s)=3n-1-s
\]
are $3n-4,3n-3,3n-2$. These consecutive triples cover every integer
at least $3n_0-4$. Given $m\geq m_0+3n_0-4$, choose $n\geq n_0$ and
$s$ so that $|E(T_{n,s})|=m-m_0$. The graph
$\Gamma=\Delta\sqcup T_{n,s}$ has $m$ edges and minimum degree at
least three. Since $n+2>t$, the component $T_{n,s}$ is preserved by
every automorphism of $\Gamma$. Thus $\Aut(\Gamma)\cong\Aut(\Delta)\cong G$.
The result follows from Theorem~\ref{thm:graph} and the faithfulness
of the action on the edges.
\end{proof}

\subsection{Examples}
We conclude with two examples in which $\dim V_2$ is relatively small.
By Theorem~\ref{thm:graph}, $V_2$ is the permutation module on the edge
set $E$, with $\sigma\omega_e=\omega_{\sigma(e)}$ for
$\sigma\in\Aut(\Gamma)$. We describe this module explicitly in each
case.

\begin{exmp}[The Petersen graph]\label{ex:petersen}
Let $X$ be the set of two-element subsets of $\{1,\ldots,5\}$. Join two
vertices if the corresponding subsets are disjoint. Each vertex has
$\binom32=3$ neighbors. Thus the Petersen graph is cubic and has ten
vertices and $15$ edges.

For $1\leq i\leq 5$, let $D_i$ be the set of the four pairs containing
$i$. Each $D_i$ is an independent set. To see that these are all the
independent sets of size four, take two of the pairs in such a set
and write them as $\{i,j\},\{i,k\}$. A pair meeting both and missing
$i$ must be $\{j,k\}$. No fourth distinct pair meets all three sides
of this triangle. Hence the four pairs have a common letter. Every
graph automorphism permutes the five $D_i$, and this action is
faithful because $D_i\cap D_j=\{\{i,j\}\}$ for $i\neq j$. Conversely,
every permutation of the letters preserves disjointness.

The resulting $S_5$-module $V_2$ has a basis indexed by partitions
of the five letters into two unordered pairs and a singleton. We obtain
\[
        \Aut(V)\cong S_5,\qquad \dim V_2=15,\qquad c(V)=51840 .
\]
\end{exmp}

\begin{exmp}[The Fano plane]\label{ex:fano}
The points of the Fano plane are the seven nonzero vectors in
$\F_2^3$, and its lines are the sets $\{x,y,x+y\}$ for distinct
points $x$ and $y$. To the incidence graph we adjoin a vertex
adjacent to all seven points. The new vertex, the points and the
lines have degrees $7$, $4$ and $3$, respectively. Hence every
automorphism fixes the new vertex and preserves the sets of points
and lines. Its action on the points determines its action on the
lines.

Let $f$ be the permutation of the points induced by an automorphism.
Since $x+y$ is the third point on the line through distinct points
$x$ and $y$, we have $f(x+y)=f(x)+f(y)$. Set $f(0)=0$. The same
identity then holds if $x=y$ or if either vector is zero. Thus $f$
is an invertible linear map. Conversely, every invertible linear map
preserves incidence and extends to an automorphism of the graph by
fixing the new vertex. Since $\F_2^\times=1$, the center of
$\GL_3(2)$ is trivial and every invertible matrix has determinant one.

There are $21$ incident point-line pairs and seven new edges. The
corresponding permutation module $V_2$ is the direct sum of the
permutation modules on incident pairs and on points. Hence
\[
   \Aut(V)\cong\GL_3(2)=\PSL_3(2),\qquad
      \dim V_2=28,\qquad c(V)=96768 .
\]
\end{exmp}

\appendix
\section{Proof of the fixed-point theorem}\label{app:descent}
We prove Theorem~\ref{thm:descent}. Throughout the appendix, $W$ is a
simple $C_2$-cofinite vertex operator algebra of CFT type, $H$ is a
finite subgroup of $\Aut(W)$ and $U=W^H$.

\subsection{The relative quotient}
For a vertex operator algebra $B$ recall that
$C_2(B)=\Span\{u_{-2}v\mid u,v\in B\}$. Put $r=|H|$,
$T=L(-1)$ and
\[
  C_2(U,W)=\Span\{b_{-2}w\mid b\in U,\ w\in W\},\qquad
  q:W\longrightarrow Q=W/C_2(U,W).
\]
The quotient $Q=\bigoplus_{j\geq 0}Q_j$ is graded by conformal weight
and is an $H$-module. The translation formula gives
$(T^{m-2} b)_{-2}=(m-1)!\,b_{-m}$ for $m\geq 2$. Since
$T U\subseteq U$, we have
\begin{equation}\label{eq:relative}
          q(b_{-m}w)=0\qquad (b\in U,\ w\in W,\ m\geq 2).
\end{equation}
For every $H$-module write $\av=r^{-1}\sum_{g\in H}g$ for the
projection onto its invariant subspace. If
$u=\sum_i (b^i)_{-2}w^i$ belongs to $U$ with $b^i\in U$, then
\[
         u=\av(u)=\sum_i(b^i)_{-2}\av(w^i)\in C_2(U).
\]
The reverse inclusion is immediate. Consequently,
\begin{equation}\label{eq:cap}
                       U\cap\ker q=C_2(U).
\end{equation}
Working modulo $C_2(U,W)$ allows us to take all the inputs of a product
of vertex operators in $W$.

Fix a positive integer $n$ and write $[n]=\{1,\ldots,n\}$. Let $a_i\in W_{h_i}$
for $i\in[n]$. For $J\subseteq[n]$ set
\begin{align*}
 \Delta_J(z_J)&=\prod_{\substack{i,j\in J\\i<j}}
                         (z_i-z_j)^{h_i+h_j},\\
 B_J(z_J)&=\Delta_J(z_J)
                  \left(\prod_{i\in J}Y(a_i,z_i)\right)\vac,\qquad
 F(z)=qB_{[n]}(z).
\end{align*}
The vertex operators are initially written in increasing order of their indices.
We take $B_\varnothing=\vac$ and extend these expressions linearly to
the tensor product of the input spaces, keeping the $h_i$ fixed.

For $m\geq h_i+h_j$, the vector $(a_i)_m a_j$ has negative weight and
is zero. By locality we can interchange two adjacent fields after
multiplication by their factor in $\Delta_J$. Thus we can order the
fields in $B_J$ arbitrarily, keeping the signs in $\Delta_J$ unchanged.
Place the field with index $i$ next to the vacuum. The creation
property $Y(a_i,z_i)\vac=e^{z_iT}a_i$ shows that no negative
power of $z_i$ occurs. Doing this for each $i\in J$ gives
\[
                 B_J(z_J)\in W[[z_J]],\qquad F(z)\in Q[[z]] .
\]
Here and below $q$ is applied to each coefficient.

\subsection{Translation of a set of variables}
For $J\subseteq[n]$ put $E_J=\bigotimes_{j\in J}W_{h_j}$. We make
the dependence of $B_J$ on the input tensor explicit. For $J\neq\varnothing$
let $x=(x_j)_{j\in J}$. Given
\[
   u=\sum_{\ell=1}^s\bigotimes_{j\in J}a_{j,\ell}\in E_J,
   \qquad a_{j,\ell}\in W_{h_j},
\]
we define
\[
   B_J(u;x)=\Delta_J(x)\sum_{\ell=1}^s
      \left(\prod_{j\in J}Y(a_{j,\ell},x_j)\right)\vac,
\]
where the product is taken in increasing order of $j$. For each
$\ell$ the regularized product is multilinear in the vectors
$a_{j,\ell}$, $j\in J$. Hence the formula is independent of the
chosen decomposition of $u$ and defines a linear map
$B_J:E_J\longrightarrow W[[x]]$. For $J=\varnothing$ we take
$E_\varnothing=\C$ and $B_\varnothing(c)=c\vac$ for $c\in\C$.

For a multi-index $\beta=(\beta_j)_{j\in J}\in\Z_{\geq 0}^{J}$, write
$x^\beta=\prod_{j\in J}x_j^{\beta_j}$. If $A=\sum_\gamma A_\gamma x^\gamma$
is a formal power series in $x$, we denote the coefficient $A_\beta$
by $[x^\beta]A$. The coefficients $A_\gamma$ may depend on other
formal variables.

Put $K=[n]\setminus J$. Under the natural identification
$E_{[n]}=E_J\otimes E_K$, we say that a tensor is
\emph{invariant on $J$} if it belongs to
\[
   E_J^H\otimes E_K
   =(\bigotimes_{j\in J}W_{h_j})^H
        \otimes\bigotimes_{k\in K}W_{h_k}.
\]
Here $H$ acts diagonally on the factors indexed by $J$ and trivially
on the remaining factors. Put $\partial_i=\partial/\partial z_i$.

\begin{lem}\label{lem:translate}
Let $\varnothing\neq J\subseteq[n]$ and $K=[n]\setminus J$.
If $a\in E_J^H\otimes E_K$, then the series $F(z)=qB_{[n]}(a;z)$
satisfies
\begin{equation}\label{eq:translate}
   (\sum_{i\in J}\partial_i)^{d_J}F(z)=0,
   \qquad d_J=1+\sum_{\substack{i\in J\\ k\in K}}(h_i+h_k).
\end{equation}
\end{lem}

\begin{proof}
By linearity it suffices to consider
\[
   a=u\otimes\bigotimes_{k\in K}a_k,\qquad
   u\in E_J^H,\quad a_k\in W_{h_k}.
\]
The map $u\mapsto B_J(u;x)$ is linear and $H$-equivariant, since
$gY(v,z)g^{-1}=Y(gv,z)$ and $g\vac=\vac$ for $g\in H$. Thus
\[
 b_\beta=[x^\beta]B_J(u;x)\in U\qquad(\beta\in\Z_{\geq 0}^{J}).
\]
We use only the invariance of $u$ under the diagonal action of $H$. The
individual factors in a decomposition of $u$ need not be $H$-invariant.

Substitute $z_i=t+x_i$ for $i\in J$, leaving $z_K$ fixed. Write
$t+x=(t+x_i)_{i\in J}$ and let $P=P(t,x,z_K)$ be the product of
the factors of $\Delta_{[n]}$ with one index in $J$ and the other
in $K$, evaluated after this substitution. Then
\[
   \Delta_{[n]}(t+x,z_K)=P\,\Delta_J(x)\Delta_K(z_K),
   \qquad \deg_t P=d_J-1.
\]
Both $P$ and $d_J$ depend only on the prescribed weights and the
index sets $J,K$.
We claim that
\begin{equation}\label{eq:reg}
   B_{[n]}(a;t+x,z_K)=P\,Y(B_J(u;x),t)B_K(z_K).
\end{equation}

By locality and multilinearity we may place the vertex operators
indexed by $J$ next to the vacuum in the regularized product.
Since simultaneous translation preserves the differences $x_i-x_j$
for $i,j\in J$, the identities $[T,Y(v,z)]=\partial_zY(v,z)$ and
$T\vac=0$ give $\partial_t B_J(u;t+x)=T B_J(u;t+x)$. Hence
\[
   B_J(u;t+x)=e^{tT}B_J(u;x)=Y(B_J(u;x),t)\vac.
\]
It follows that
\begin{equation}\label{eq:beforelocal}
   B_{[n]}(a;t+x,z_K)
   =P\,\Delta_K(z_K)\left(\prod_{k\in K}Y(a_k,z_k)\right)
       Y(B_J(u;x),t)\vac.
\end{equation}

Fix a monomial $x^\alpha$. Only the coefficients $b_\beta$ with
$\beta\leq\alpha$ componentwise can contribute to the coefficient
of $x^\alpha$ in \eqref{eq:beforelocal}, since $P$ is a polynomial.
For the finitely many pairs $(b_\beta,a_k)$ with $\beta\leq\alpha$
and $k\in K$, choose a common locality exponent $N=N(\alpha)\geq 0$.
Then
\[
   (t-z_k)^N[Y(b_\beta,t),Y(a_k,z_k)]=0
   \qquad(\beta\leq\alpha,\ k\in K).
\]
Put $R_\alpha=\prod_{k\in K}(t-z_k)^N$. Multiplying the coefficient
of $x^\alpha$ in \eqref{eq:beforelocal} by $R_\alpha$ and commuting
each $Y(b_\beta,t)$ past the vertex operators indexed by $K$ gives
\[
   R_\alpha[x^\alpha]B_{[n]}(a;t+x,z_K)
   =R_\alpha[x^\alpha]\bigl(P\,Y(B_J(u;x),t)B_K(z_K)\bigr).
\]
The coefficient on the left lies in $W[[t,z_K]]$, and the one on
the right lies in $W((t))[[z_K]]$ by lower truncation applied to
each coefficient of $B_K(z_K)$. Since $R_\alpha$ has constant term
$t^{N|K|}$ as a series in $z_K$, it is invertible in
$\C((t))[[z_K]]$. Cancelling $R_\alpha$ proves \eqref{eq:reg}
coefficient by coefficient.

Finally, we apply \eqref{eq:relative} to each coefficient $b_\beta\in U$.
Thus $qY(b_\beta,t)w$ has no positive powers of $t$ for any $w\in W$.
Applying $q$ to \eqref{eq:reg} and using $\deg_t P=d_J-1$, we see
that $F(t+x,z_K)$ has no powers of $t$ above $d_J-1$. Since
$F(t+x,z_K)\in Q[[t,x,z_K]]$, it is a polynomial in $t$ of degree
less than $d_J$. The chain rule now gives
\[
   0=\left.\partial_t^{d_J}F(t+x,z_K)\right|_{t=0}
    =\left(\sum_{i\in J}\frac{\partial}{\partial x_i}\right)^{d_J}
       F(x,z_K),
\]
which proves \eqref{eq:translate}.
\end{proof}

\subsection{Mixed derivatives}
We recall the first assertion of \cite[Lemma~4.2]{Riesen} and include
its proof. The invariant tensor in the lemma need not be decomposable.

\begin{lem}\label{lem:invariant}
Let $E_1,\ldots,E_r$ be finite-dimensional $H$-modules, where
$r=|H|$. Then
\[
 \bigotimes_{i=1}^r E_i
   =\sum_{\varnothing\neq J\subseteq[r]}
     (\bigotimes_{i\in J}E_i)^H
          \otimes\bigotimes_{i\notin J}E_i
\]
under the natural reorderings of the factors.
\end{lem}

\begin{proof}
Let $S$ be the symmetric algebra of $\bigoplus_{i=1}^r E_i$ and let
$S_+$ be the ideal of elements of positive degree. For $u\in S_+$ the
polynomial
\[
           \prod_{g\in H}(s-gu)=s^r+c_1s^{r-1}+\cdots+c_r
\]
has all its nonleading coefficients $c_i$ in $(S_+)^H$. Substituting
$s=u$ makes the factor corresponding to the identity vanish. It follows
that $u^r\in S(S_+)^H$. Replacing $u$ by $\sum_{i=1}^r t_i u_i$ with
$u_i\in S_+$ and comparing coefficients of $t_1\cdots t_r$, we obtain
$r!u_1\cdots u_r\in S(S_+)^H$. Hence $S_+^r\subseteq S(S_+)^H$.

For $\alpha\in\Z_{\geq 0}^r$, let
$S_\alpha=\bigotimes_{i=1}^r\operatorname{Sym}^{\alpha_i}E_i$
be the component of $S$ of multidegree $\alpha$. Since $H$ preserves
each $S_\alpha$, every multihomogeneous component of an $H$-invariant
element is $H$-invariant. Taking the component of multidegree
$\mathbf{1}=(1,\ldots,1)$ in the above inclusion gives
\[
 \bigotimes_{i=1}^r E_i
 = (S_+^r)_{\mathbf{1}}
 \subseteq \bigl(S(S_+)^H\bigr)_{\mathbf{1}}
 = \sum_{\substack{\alpha+\beta=\mathbf{1}\\ \beta\ne 0}}
      S_\alpha(S_\beta)^H.
\]
For each $i$, the nonnegative integers $\alpha_i$ and $\beta_i$ sum
to one. Thus $\beta$ is the characteristic vector of a nonempty
subset $J$ of $[r]$ and $\alpha$ is the characteristic vector of
its complement. Reordering the tensor factors, we obtain
\[
 S_\alpha(S_\beta)^H
 = (\bigotimes_{i\in J}E_i)^H
      \otimes\bigotimes_{i\notin J}E_i.
\]
The reverse inclusion is immediate.
\end{proof}

We next establish the vacuum coefficient property needed in the
induction. It does not require self-contragredience.

\begin{lem}\label{lem:vacuum-pairing}
Let $W$ be a simple vertex operator algebra of CFT type and let $H$
be a finite subgroup of $\Aut(W)$. Define a bilinear form $\beta$
on $W$ by
\[
   a_{p+q-1}v=\beta(a,v)\vac
   \qquad (a\in W_p,\ v\in W_q).
\]
Then $\beta$ is $H$-invariant. Moreover, for every $q\geq 0$ and
every $0\ne v\in W_q$, there exist $p\geq 0$ and $a\in W_p$ such
that both $\beta(a,v)$ and $\beta(v,a)$ are nonzero.
\end{lem}

\begin{proof}
Fix $0\ne v\in W_q$. Since $W$ is simple as a $W$-module, we have
\[
 W=\Span\{a_nv\mid a\in W,\ n\in\Z\}
\]
by \cite[Corollary~4.2]{DM}. Taking the weight-zero
component, we obtain
\[
 \C\vac=\Span\{a_{p+q-1}v\mid a\in W_p,\ p\geq 0\}.
\]
Thus $\beta(a,v)\ne 0$ for some $p\geq 0$ and $a\in W_p$.
By skew symmetry,
\[
 Y(a,z)v=e^{zT}Y(v,-z)a.
\]
Taking the weight-zero component and noting that $T$
raises weights, we obtain
\[
 \beta(a,v)=(-1)^{p+q}\beta(v,a)
\]
for $a\in W_p$. Hence the same $a$ satisfies $\beta(v,a)\ne 0$.
Finally, automorphisms preserve weights,
modes and $\vac$, so $\beta(ga,gv)=\beta(a,v)$ for
all $g\in H$.
\end{proof}

We now prove that the regularized product $F$ is a polynomial for
arbitrary inputs. It suffices to show that a sufficiently high power
of each $\partial_i$ annihilates $F$. Lemma~\ref{lem:translate}
gives a differential equation involving a sum of partial derivatives
when the input tensor is invariant on a set of positions. To pass
from these sums to the individual derivatives, we consider
$D_I=\prod_{i\in I}\partial_i$ for $\varnothing\ne I\subseteq[n]$.
For sufficiently large $|I|$, Lemma~\ref{lem:invariant} gives enough
equations to show that a power of $D_I$ annihilates $F$. We then
argue by descending induction on $|I|$. At each step we adjoin two
auxiliary fields and use the vacuum coefficient to recover the
original product up to a monomial factor.

\begin{lem}\label{lem:mixed}
Fix $n\geq 1$ and weights $h_1,\ldots,h_n$. For
$a\in E_{[n]}=\bigotimes_{i=1}^n W_{h_i}$, write
$F_a(z)=qB_{[n]}(a;z)\in Q[[z_1,\ldots,z_n]]$.
For each nonempty $I\subseteq[n]$ there is an integer
$N=N(I,n,h_1,\ldots,h_n)\geq 1$ such that
\begin{equation}\label{eq:mixed}
    D_I^N F_a(z)=\Bigl(\prod_{i\in I}\partial_i^N\Bigr)F_a(z)=0
    \qquad\text{for all }a\in E_{[n]}.
\end{equation}
\end{lem}

\begin{proof}
We argue by descending induction on $k=|I|$. At each step we prove
the assertion simultaneously for all $n\geq k$ and all choices of
weights, since the induction step introduces two more variables.

\smallskip
\noindent\emph{The case $k\geq 2r-1$.}
Fix $B\subseteq I$ with $|B|=r$. Applying Lemma~\ref{lem:invariant}
to the factors indexed by $B$ and leaving the other factors unchanged,
we can write
\[
    a=\sum_{\varnothing\ne J\subseteq B}a^{(J)},\qquad
    a^{(J)}\in E_J^H\otimes E_{[n]\setminus J}.
\]
By Lemma~\ref{lem:translate}, the operator
$(\sum_{j\in J}\partial_j)^{d_J}$ annihilates $F_{a^{(J)}}$.
Since these operators commute and $F_a=\sum_J F_{a^{(J)}}$, we have
\[
    P_B(\partial)F_a=0,\qquad
    P_B(\xi)=\prod_{\varnothing\ne J\subseteq B}
                 \Bigl(\sum_{j\in J}\xi_j\Bigr)^{d_J},
\]
where $d_J$ is given by \eqref{eq:translate}.

Let $c=(c_1,\ldots,c_n)\in\C^n$ satisfy $P_B(c)=0$
for every subset $B\subseteq I$ with $|B|=r$.
By the definition of $P_B$, every $r$-element subset $B$ of $I$
contains a nonempty subset $J$ such that $\sum_{j\in J}c_j=0$.
We claim that $c_i=0$ for some $i\in I$.

Suppose that all the $c_i$ with $i\in I$ are nonzero. We use the
half-plane argument of \cite[Lemma~4.4]{Riesen}. Rotate these points
about the origin so that none lies on the imaginary axis. Such a
rotation exists since each point excludes only two angles in
$[0,2\pi)$. At least $r$ of the $k$ indices must correspond to points
on the same side of the axis, since otherwise $k\leq 2(r-1)$.
After a further half-turn if necessary, we have a rotation
$z\mapsto\lambda z$ and a set $B\subseteq I$ of $r$ indices such that
$\operatorname{Re}(\lambda c_i)>0$ for all $i\in B$. Hence for every
nonempty $J\subseteq B$,
\[
    \operatorname{Re}\Bigl(\lambda\sum_{j\in J}c_j\Bigr)
       =\sum_{j\in J}\operatorname{Re}(\lambda c_j)>0.
\]
Thus $\sum_{j\in J}c_j\ne 0$ for every nonempty $J\subseteq B$,
contradicting $P_B(c)=0$.

It follows that $\prod_{i\in I}\xi_i$ vanishes at every common zero
of the $P_B$. By the Nullstellensatz, for some integer $N\geq 1$
we can write
\[
    \Bigl(\prod_{i\in I}\xi_i\Bigr)^N
      =\sum_{\substack{B\subseteq I\\ |B|=r}}R_B(\xi)P_B(\xi),
\]
with $R_B\in\C[\xi_1,\ldots,\xi_n]$. Since the partial derivatives
commute, we may replace each $\xi_i$ by $\partial_i$. Applying the
resulting identity to $F_a$ gives
\[
    D_I^N F_a=\sum_{\substack{B\subseteq I\\ |B|=r}}
        R_B(\partial)P_B(\partial)F_a=0,
\]
since $P_B(\partial)F_a=0$ for every $B$. The polynomials $P_B$ are
independent of $a$, so the same $N$ works for every $a$ in
\eqref{eq:mixed}.

\smallskip
\noindent\emph{The induction step.}
Let $1\leq k<2r-1$ and assume the assertion for sets of size $k+1$
in any number of variables. We may assume $E_{[n]}\ne 0$, since
otherwise the assertion is immediate. Fix $j\in I$ and decompose $W_{h_j}$
into irreducible $H$-submodules. Since $a\mapsto F_a$ is linear,
it suffices to find, for each summand $E$, a common exponent for
all simple tensors $a=a_1\otimes\cdots\otimes a_n$ with $a_j\in E$.

Fix such a summand $E$. Applying Lemma~\ref{lem:vacuum-pairing} to
a nonzero vector of $E$, we can choose $b\geq 0$ such that the map
\[
    \rho:W_b\longrightarrow E^*,\qquad
    \rho(f)(v)=\beta(f,v)\quad(v\in E),
\]
is nonzero. The dual action on $E^*$ is given by
$(g\lambda)(v)=\lambda(g^{-1}v)$ for $g\in H$. Thus the
$H$-invariance of $\beta$ gives
\[
  \rho(gf)(v)=\beta(gf,v)=\beta(f,g^{-1}v)=(g\rho(f))(v).
\]
Hence $\rho$ is an $H$-module homomorphism. Since $E^*$ is irreducible,
$\rho$ is surjective. By complete reducibility it has an $H$-equivariant
right inverse $\sigma:E^*\longrightarrow W_b$. Choose a basis
$e_1,\ldots,e_\ell$ of $E$ with dual basis $e_1^*,\ldots,e_\ell^*$
and put $f_s=\sigma(e_s^*)$. Then $\sum_s e_s\otimes f_s$ is
$H$-invariant, being the image of the identity tensor in
$E\otimes E^*$ under $\id_E\otimes\sigma$. Since
$\rho(f_s)=e_s^*$, we have
\begin{equation}\label{eq:dual}
    (f_s)_{b+h_j-1}a_j=e_s^*(a_j)\vac
    \qquad(1\leq s\leq\ell).
\end{equation}

Let $a^{(s)}$ be obtained from $a$ by replacing $a_j$ by $e_s$.
Adjoin the variables $x=z_{n+1}$ and $y=z_{n+2}$ and extend the
list of input weights by $h_{n+1}=b$ and $h_{n+2}=h_j$. Put
\[
   \widetilde a=\sum_{s=1}^\ell a^{(s)}\otimes f_s\otimes a_j,
   \qquad F_{\widetilde a}(z,x,y)=qB_{[n+2]}(\widetilde a;z,x,y).
\]
The tensor $\widetilde a$ is invariant on $\{j,n+1\}$, since the
tensor in these two positions is $\sum_s e_s\otimes f_s$.
Applying the induction hypothesis to $I\cup\{n+1\}$ and
Lemma~\ref{lem:translate} to $\{j,n+1\}$, respectively, gives
\begin{equation}\label{eq:operators}
   \partial_x^M D_I^M F_{\widetilde a}=0,\qquad
   (\partial_j+\partial_x)^d F_{\widetilde a}=0,
\end{equation}
where $M\geq 1$ and $d=d_{\{j,n+1\}}$ are independent of $a$ for
the fixed list of weights $h_1,\ldots,h_n,b,h_j$.

Every term in the binomial expansion of
\[
   \partial_j^{M+d-1}
      =\bigl((\partial_j+\partial_x)-\partial_x\bigr)^{M+d-1}
\]
contains either $\partial_x^M$ or $(\partial_j+\partial_x)^d$ as a
factor. Since all the derivatives commute, \eqref{eq:operators} gives
$\partial_j^{M+d-1}D_I^M F_{\widetilde a}=0$. Applying
$\prod_{i\in I\setminus\{j\}}\partial_i^{M+d-1}$ yields
\begin{equation}\label{eq:enlarged}
   D_I^{N_E}F_{\widetilde a}=0,\qquad N_E=2M+d-1.
\end{equation}

We now take the constant term in $x$ and $y$. Setting $y=0$ replaces
$Y(a_j,y)\vac$ by $a_j$ and $(x-y)^{b+h_j}$ by $x^{b+h_j}$.
By the weight grading and \eqref{eq:dual},
\[
   x^{b+h_j}Y(f_s,x)a_j\in e_s^*(a_j)\vac+xW[[x]].
\]
For each $i\in[n]$, the factors
$(z_i-x)^{h_i+b}(z_i-y)^{h_i+h_j}$ contribute
$z_i^{2h_i+b+h_j}$ to the constant term. Since
$\sum_s e_s^*(a_j)a^{(s)}=a$, we obtain
\begin{equation}\label{eq:recoverF}
   F_{\widetilde a}(z,0,0)=
       \Bigl(\prod_{i=1}^n z_i^{2h_i+b+h_j}\Bigr)F_a(z).
\end{equation}

Taking the constant term in $x,y$ commutes with $D_I$. Thus
\eqref{eq:enlarged} shows that $D_I^{N_E}$ annihilates the right-hand
side of \eqref{eq:recoverF}. A series in $Q[[z]]$ is annihilated
by $D_I^{N_E}$ precisely when every monomial with nonzero coefficient
has exponent less than $N_E$ in at least one variable $z_i$ with
$i\in I$. Indeed, distinct monomials that survive differentiation
have distinct images. Multiplication by the monomial in
\eqref{eq:recoverF} cannot decrease any exponent, so
$D_I^{N_E}F_a(z)=0$ as well.

Since $b$ was fixed for each summand $E$, the exponent $N_E$ works
for every simple tensor with $a_j\in E$. Taking $N=\max_E N_E$ over
the finitely many summands of $W_{h_j}$ and using linearity gives
\eqref{eq:mixed} for every $a\in E_{[n]}$.
\end{proof}

\begin{cor}\label{cor:uniform}
Let $X$ be a finite-dimensional graded subspace of $W$ and let $s\geq 1$.
There is an integer $B_s\geq 0$ such that for all $1\leq n\leq s$ and
$a_1,\ldots,a_n\in X$ the coefficients of
\begin{equation}\label{eq:product}
             qY(a_1,z_1)\cdots Y(a_n,z_n)\vac
\end{equation}
belong to $\bigoplus_{m=0}^{B_s}Q_m$.
\end{cor}

\begin{proof}
First suppose that the $a_i$ are homogeneous. Applying
Lemma~\ref{lem:mixed} with $I=\{i\}$ for each $i$ bounds the degree of
$F$ in every variable. Thus $F$ is a polynomial. The coefficient of a
monomial of total degree $l$ in $F$ has conformal weight
\[
                         \sum_{i=1}^n h_i+l-\deg\Delta_{[n]} .
\]
Indeed, the coefficient of $z_i^k$ in $Y(a_i,z_i)$ is $(a_i)_{-1-k}$,
which raises weight by $h_i+k$, and the polynomial $\Delta_{[n]}$
is homogeneous. Thus the coefficients of $F$ have bounded weights.

In the ordered Laurent series space $Q((z_1))\cdots((z_n))$ we
recover \eqref{eq:product} by multiplying $F$ by the scalar series
$\Delta_{[n]}^{-1}$. For $i<j$ each inverse power of $z_i-z_j$ is
expanded in nonnegative powers of $z_j/z_i$. All coefficients of
the product are linear combinations of the finitely many coefficients
of $F$ and so satisfy the same weight bound. A homogeneous basis of
$X$ gives only finitely many lists of length at most $s$. Taking the
maximum of the corresponding bounds proves the assertion.
\end{proof}

\subsection{The associated graded algebra}
The bound $B_s$ in Corollary~\ref{cor:uniform} depends on the length of
the product. To obtain a uniform bound, we need to group factors that
need not be consecutive. We do this in the commutative algebra
associated to Li's filtration of $W$.

\begin{proof}[Proof of Theorem~\ref{thm:descent}]
Let $\fl^p W$ be Li's decreasing filtration. For $p\geq 0$ it is
spanned by the words
\[
      (a_1)_{-1-k_1}\cdots(a_n)_{-1-k_n}w,\qquad
        k_i\geq 0,\quad \sum_i k_i\geq p,\quad a_i,w\in W .
\]
In particular, $\fl^0W=W$ and $\fl^1W=C_2(W)$. Set
\[
       A^p=\fl^pW/\fl^{p+1}W,\qquad
       A=\gr W=\bigoplus_{p\geq 0}A^p .
\]
By \cite[Theorem~2.12 and Corollary~3.6]{Li}, $A$ is a commutative
associative algebra with multiplication induced by the $(-1)$-product.
The translation operator $T=L(-1)$ induces a derivation $\partial$ of
$A$ given by
\[
   \partial(u+\fl^{p+1}W)=Tu+\fl^{p+2}W\in A^{p+1}
   \qquad (u\in\fl^pW).
\]
We keep the conformal weight grading in addition to the filtration
grading.

Give $U$ the intersection filtration $\fl^pU=U\cap\fl^pW$ and give
$U/C_2(U)$ the induced quotient filtration. The finite group $H$
preserves $\fl^pW$. If an element of $\fl^pW/\fl^{p+1}W$ is
invariant, averaging any representative gives a representative in
$\fl^pU$. It follows that $\gr U=A^H$ for this filtration. Since
$C_2(U)$ is an ideal for the $(-1)$-product on $U$, projection induces
a surjective homomorphism of graded algebras
\begin{equation}\label{eq:graded}
                 A^H=\gr U\twoheadrightarrow
                       R=\gr\bigl(U/C_2(U)\bigr).
\end{equation}
In particular, an invariant symbol having a representative in
$C_2(U)$ has zero image in $R$.

By complete reducibility in each conformal weight, we may choose a
graded $H$-stable subspace $X$ of $W$ such that $W=X\oplus C_2(W)$.
The quotient map identifies $X$ with $A^0=W/C_2(W)$, which is finite
dimensional by the $C_2$-cofiniteness of $W$. For $a\in X$ write
$\bar a=a+C_2(W)\in A^0$. Then
\[
          \partial^k\bar a=T^ka+\fl^{k+1}W\in A^k
          \qquad (k\geq 0).
\]
By Li's spanning result \cite[Corollary~4.3, (4.8)]{Li}, each
$A^p$ is spanned by monomials of the form
\begin{equation}\label{eq:monomial}
   M=(\partial^{k_1}\bar a_1)\cdots(\partial^{k_n}\bar a_n),
   \qquad k_1>\cdots>k_n\geq 0,\quad \sum_{i=1}^n k_i=p,
\end{equation}
where $n\geq 1$ and $a_1,\ldots,a_n\in X$ are homogeneous.
We call $n$ the length of $M$.

Since the monomials in \eqref{eq:monomial} span $A$, their averages
$\av(M)$ span $A^H$.
A lift of $M$ to $\fl^pW$ is
\begin{equation}\label{eq:lift}
  \begin{aligned}
    \widehat M&=(T^{k_1}a_1)_{-1}\cdots
                         (T^{k_n}a_n)_{-1}\vac\\
     &=\left(\prod_{i=1}^n k_i!\right)
            (a_1)_{-1-k_1}\cdots(a_n)_{-1-k_n}\vac .
  \end{aligned}
\end{equation}
It has weight $\sum_i(\wt a_i+k_i)$. Up to the displayed scalar,
$q\widehat M$ is the coefficient of $z_1^{k_1}\cdots z_n^{k_n}$ in
\eqref{eq:product}. For the constants $B_s$ of
Corollary~\ref{cor:uniform} we have proved
\begin{equation}\label{eq:cutoff}
       n\leq s,\quad\wt\widehat M>B_s
                  \quad\Longrightarrow\quad \widehat M\in\ker q .
\end{equation}
Both the symbol and the lift in \eqref{eq:monomial} and
\eqref{eq:lift} depend $H$-equivariantly on the input tensor.

\smallskip
\noindent\emph{Bounding the length.}
We claim that
\[
   n>r+B_r\quad\Longrightarrow\quad
   \av(M)\text{ has zero image in }R.
\]
Suppose that $n>r+B_r$. Since the $k_i$ are distinct, at most
$B_r+1$ of them lie in $\{0,1,\ldots,B_r\}$. Thus at least $r$ of
them exceed $B_r$. As $k_1>\cdots>k_n$, the first $r$ have this
property. We will use \eqref{eq:cutoff} with $s=r$ on an invariant
factor formed from some of these $r$ positions.

Put $h_i=\wt a_i$ and $X_{h_i}=X\cap W_{h_i}$. Applying
Lemma~\ref{lem:invariant} to $X_{h_1},\ldots,X_{h_r}$ and leaving
the remaining factors unchanged, we can write
$a_1\otimes\cdots\otimes a_n$ as a sum of tensors of the form
\[
 u_J\otimes u_{J^c},\qquad
 u_J\in\left(\bigotimes_{j\in J}X_{h_j}\right)^H,\qquad
 u_{J^c}\in\bigotimes_{i\in J^c}X_{h_i},
\]
where $\varnothing\ne J\subseteq[r]$ and $J^c=[n]\setminus J$.
The set $J$ may vary from one summand to another.

For each summand, apply \eqref{eq:monomial} separately to $u_J$ and
$u_{J^c}$, keeping the exponent $k_i$ at each position $i$ and
extending by linearity. Denote the resulting elements of $A$ by
$M_J$ and $M_{J^c}$, respectively. Thus $M$ is a sum of products
$M_JM_{J^c}$, with the empty product understood to be $1$.

Write $u_J$ as a sum of simple tensors. Apply \eqref{eq:lift} to
each of them, taking the indices in $J$ in increasing order, and
add the resulting words to obtain a lift $\widehat M_J$ of $M_J$.
Each word has length $|J|\leq r$ and conformal weight
\[
       \sum_{j\in J}(h_j+k_j)\geq\sum_{j\in J}k_j>B_r,
\] For every finite group $G$ and every sufficiently large integer $m$, we
construct a strongly rational holomorphic vertex operator algebra $V$ of
central charge $3456m$ with $V_1=0$ and $\dim V_2=m$ whose full automorphism
group is isomorphic to $G$ and acts faithfully on $V_2$. To each nonempty
finite simple graph $\Gamma$ of minimum degree at least three we associate such
an algebra with $m=|E(\Gamma)|$ and $G=\mathrm{Aut}(\Gamma)$. Its weight two
subspace is the permutation module on the edges of $\Gamma$. We show that the
algebra $V_2$ and the operators $u_1$ on $V_4$ for $u\in V_2$ determine
$\Gamma$ up to isomorphism. The construction uses two holomorphic extensions of
a common fixed-point subalgebra. We also give a short and direct proof of
Riesen's theorem that $C_2$-cofiniteness and strong rationality are preserved
under taking fixed points of finite groups of automorphisms.
since $J$ is nonempty and $k_j>B_r$ for every $j\in J$. By
\eqref{eq:cutoff} with $s=r$, each word belongs to $\ker q$.
Since $H$ fixes $u_J$ as a whole and the lift in \eqref{eq:lift}
is $H$-equivariant, $H$ fixes the sum $\widehat M_J$. Thus
\eqref{eq:cap} gives
\[
                 \widehat M_J\in U\cap\ker q=C_2(U).
\]
It follows from \eqref{eq:graded} that $M_J$ maps to zero in $R$.

The factorization takes place in the commutative algebra $A$. Since
$M_J$ is $H$-invariant, we have
\[
                \av(M_JM_{J^c})=M_J\av(M_{J^c}).
\]
Both factors on the right belong to $A^H$. Since $M_J$ maps to
zero in $R$, so does their product by \eqref{eq:graded}. Summing
over the decomposition of $M$ proves the claim.

\smallskip
\noindent\emph{Bounding the conformal weight.}
The images of the $\av(M)$ with $n\leq r+B_r$ now span $R$.
We can therefore apply \eqref{eq:cutoff} to the entire word with
$s=r+B_r$. If $\wt\widehat M>B_{r+B_r}$, then $\widehat M\in\ker q$.
Since $\ker q$ is $H$-stable, we obtain
\[
       \av(\widehat M)\in U\cap\ker q=C_2(U).
\]
Thus $\av(M)$ has zero image in $R$, and hence $R_m=0$ for all
$m>B_{r+B_r}$.

Finally, a homogeneous word in $\fl^pW$ has weight at least $p$ by
the assumption that $W$ is of CFT type. Hence the filtration is finite in each weight,
and passing to the associated graded space preserves the dimension of
each weight subspace. We conclude that
\[
                         \dim U/C_2(U)=\dim R<\infty .
\]
If $W$ is strongly rational, \cite[Corollary~4.23]{Mc1} now gives
strong rationality of $U$.
\end{proof}

We conclude by comparing our proof with Riesen's. In both proofs,
simultaneously translating the variables associated to an
$H$-invariant tensor gives differential equations for regularized
products of vertex operators in $W/C_2(U,W)$. Both proofs also use
vacuum coefficients to remove auxiliary fields.

To obtain the uniform weight bound in \cite[Proposition~4.1]{Riesen},
Riesen adjoins several pairs of auxiliary fields and uses a
module-theoretic support argument. In Lemma~\ref{lem:mixed} we adjoin
one pair at each step of a descending induction on the number of
variables in a mixed derivative. Riesen then deduces $C_2$-cofiniteness
from the strong finite generation of $U$ and the isomorphism
$X_U\cong X_W/H$ of associated varieties. We use Li's spanning result
to bound the conformal weights in $U/C_2(U)$ directly. The key point
is that the derivative orders in the spanning monomials are strictly
decreasing.

\section{A bound for the exponent of the fourth cohomology of the Monster}\label{app:monster}

In Lemma~\ref{lem:trivial} the Monster acts diagonally on $144m$
tensor factors. We need only show that the exponent of $H^4(\M,\Z)$
divides $144$. We use the local subgroups considered in the proof of
\cite[Theorem~8.6]{JT}. Write $H^i(G)=H^i(G,\Z)$ and denote the
$p$-primary part by a subscript $(p)$.

\begin{lem}\label{lem:monster-exponent}
We have $144H^4(\M,\Z)=0$.
\end{lem}

\begin{proof}
Restriction to a subgroup containing a Sylow $p$-subgroup is
injective on the $p$-primary part. Indeed, restriction followed by
transfer is multiplication by the index, which is prime to $p$.
For $p\geq 5$, the vanishing of $H^4(\M)_{(p)}$ is proved in
\cite[Lemma~2.2 and p.~35]{JT}. Lemma~2.2 there covers $p=11$ and
$p\geq 17$. For $p=5,7,13$, the proof uses the normalizers of the
cyclic subgroups generated by elements of classes $5B,7B,13B$,
respectively, and the central character argument on p.~35. In
particular, by \cite[Proposition~6.2]{JT}, the outer automorphism of
$2J_2$ acts on the $5$-primary part of $H^4(2J_2)$ by multiplication
by $49\equiv-1\pmod 5$. It remains to show that the exponents of the
$2$- and $3$-primary parts divide $16$ and $9$, respectively.

\smallskip
\noindent\emph{The prime $2$.}
Let $N=2^{1+24}{\cdot}\mathrm{Co}_1$ be the centralizer of an
involution of class $2B$ and let $\pi:N\to\mathrm{Co}_1$ be the
quotient map. The index of $N$ is odd. For $x\in H^4(\M)_{(2)}$,
we have
\[
 16\operatorname{res}^{\M}_N x=\pi^*y,
 \qquad y\in H^4(\mathrm{Co}_1)_{(2)}.
\]
To see this, put $Q=\ker\pi$. The calculation in the proof of
\cite[Lemma~3.3.1]{JF}, together with the exponential sequence
relating circle and integral coefficients, shows that the exponents
of $H^j(Q)$ for $j=4,3,2$ divide $4,2,2$, respectively. Since
$H^1(Q)=0$, the Lyndon--Hochschild--Serre filtration shows that
multiplication by $4\cdot2\cdot2$ sends every class in $H^4(N)$
into the image of inflation.

We choose a subgroup $K$ of $N$ of order $16$ such that
$(\pi|_K)^*$ is injective on $H^4(\mathrm{Co}_1)_{(2)}$.
By \cite[p.~35]{JT}, $N$ contains a subgroup $S\cong 6\mathrm{Suz}$
with $H=\pi(S)\cong 3\mathrm{Suz}$. Let
$q:\mathrm{Co}_0\to\mathrm{Co}_1$ be the double cover. The diagram
in \cite[p.~28]{JT} gives a subgroup $S_0\cong 6\mathrm{Suz}$ of
$\mathrm{Co}_0$ with $q(S_0)\cong 3\mathrm{Suz}$. We may assume
that $q(S_0)=H$. Indeed, by the
\href{https://www.math.rwth-aachen.de/~Thomas.Breuer/ctbllib/ctbltoc/data/Co1.html}{list of maximal subgroups of $\mathrm{Co}_1$},
the only maximal subgroups whose orders are divisible by $|H|$
form one conjugacy class of type $3\mathrm{Suz}{\cdot}2$.
Since $3\mathrm{Suz}$ is perfect, any copy of it in such a maximal
subgroup coincides with the indicated subgroup of index two.
The conjugating element in $\mathrm{Co}_1$ lifts to $\mathrm{Co}_0$.

Both $S$ and $S_0$ are universal central extensions of
$H/Z(H)\cong\mathrm{Suz}$. Hence there is an isomorphism
$\varphi:S\to S_0$ over $H/Z(H)$. In fact, $q\varphi=\pi|_S$,
since the map $s\mapsto q(\varphi(s))\pi(s)^{-1}$ is a
homomorphism from the perfect group $S$ to $Z(H)$ and is therefore
trivial. Let $K_0=2D_8$ be the binary dihedral subgroup of $S_0$
in the proof of \cite[Lemma~6.9]{JT} and put $K=\varphi^{-1}(K_0)$.
Under the identification of $K$ with $K_0$ by $\varphi$,
$(\pi|_K)^*$ is the composite
\[
 H^4(\mathrm{Co}_1)_{(2)}\xrightarrow{q^*}
 H^4(\mathrm{Co}_0)_{(2)}
 \xrightarrow{\operatorname{res}^{\mathrm{Co}_0}_{K_0}} H^4(K_0).
\]
By the proof of \cite[Theorem~5.3]{Co}, the first map embeds the
cyclic group of order $4$ into the cyclic group of order $8$.
By the proof of \cite[Lemma~4.1]{Co}, the second map sends a
generator of the latter group to an element of order $8$. Thus the
composite is injective. Since $|K|=16$ annihilates $H^4(K)$,
restricting the inflation identity to $K$ gives $(\pi|_K)^*y=0$.
Hence $y=0$, and transfer gives $16x=0$.

\smallskip
\noindent\emph{The prime $3$.}
By \cite[p.~35]{JT}, a Sylow $3$-subgroup of $\M$ is contained in a
subgroup $N_3$ of shape $P{\cdot}L_3$, where $P=3^{1+12}$ is
extraspecial of exponent $3$ and $L_3=2\mathrm{Suz}{\cdot}2$.
Put $E=P/Z(P)\cong\F_3^{12}$. We first show that
\[
 H^2(P)\cong E^*,\qquad H^3(P)\cong
 \Lambda^2 E^*/\langle\omega\rangle,\qquad 3H^4(P)=0,
\]
where $\omega$ is the nondegenerate alternating form defining the
central extension $C_3\to P\to E$. The first two isomorphisms are
$L_3$-equivariant.

To see why the extension class lies in
$\Lambda^2 E^*$, note that the extension splits over every line in
$E$ since $P$ has exponent $3$. Thus its component in the Bockstein
summand of $H^2(E,\F_3)$ vanishes, as this summand is detected by
restriction to lines. The commutator pairing determines $\omega$
up to a choice of generator of $Z(P)$, so the line
$\langle\omega\rangle$ is $L_3$-stable. We use the quotient directly. Indeed,
in a symplectic basis with dual pairs $x_i,y_i$ the contraction on
$\Lambda^2 E^*$ takes $\omega=\sum_{i=1}^6 x_i\wedge y_i$ to
$6=0$ in $\F_3$, so its kernel does not complement this line.

Consider the integral Lyndon--Hochschild--Serre spectral sequence
of this central extension. Its odd rows vanish and hence
$E_3=E_2$. Let $u$ generate $H^2(C_3)$ and denote by $\beta_{\Z}$
and $\beta$ the integral and mod $3$ Bocksteins, respectively.
In the row of degree two the differential is, up to sign,
\[
 d_3^{i,2}(fu)=\beta_{\Z}(f\omega),\qquad f\in H^i(E,\F_3).
\]
Here $fu$ denotes the class with coefficients in $H^2(C_3)$.
Choose a section $E\to P$ preserving the identity and use normalized
cochains. Lift the resulting central coordinate on $P$ to an integral
cochain $v$ and choose an integral lift $\Omega$ of the factor set,
with sign chosen so that $dv=3U+\Omega$. We suppress inflation of
cochains from $E$. Then $U$ restricts to a representative of $u$
on the central subgroup and $dU=-d\Omega/3$. If $F$ lifts a cocycle
representing $f$ and $dF=3B$, then
\[
 d\bigl(F\smile U+(-1)^i B\smile v\bigr)
      =-d(F\smile\Omega)/3.
\]
With respect to the filtration by base degree, $F\smile U$ has
filtration degree at least $i$. It represents $fu$ in bidegree
$(i,2)$ because the restriction of $U$ to $C_3$ represents $u$.
The term $B\smile v$ has filtration degree at least $i+1$. The
right-hand side is inflated from a cocycle of degree $i+3$ on $E$
representing $\pm\beta_{\Z}(f\omega)$. This proves the formula for
$d_3^{i,2}$.

Recall that $H^*(E,\F_3)=\Lambda(E^*)\otimes S(\beta E^*)$, where
the exterior generators have degree one and the polynomial generators
have degree two. The Bockstein $\beta$ is injective on each positive
exterior power. Indeed, each term obtained by replacing one exterior
generator by the corresponding polynomial generator determines the
original monomial uniquely.

Multiplication by $\omega$ is injective on $\Lambda^i E^*$ for
$i=0,1,2$. This is clear for $i=0$. For $i=1$, we recover the
coefficient of each basis vector by adjoining a symplectic pair
that does not contain that vector. For $i=2$, we recover the
coefficient of a monomial involving two distinct symplectic pairs
by adjoining a third pair. If $\sum_i a_i x_i\wedge y_i$ belongs
to the kernel, then $a_i+a_j=0$ for all $i\ne j$, so all $a_i$
vanish. Thus the reduction of $d_3^{i,2}$ modulo $3$ is injective
on these exterior powers.

For $f\in\beta E^*$, the reduction of $d_3^{2,2}(fu)$ is
$\pm f\beta(\omega)$. Since the cohomology ring is free over its
polynomial part, this class is nonzero for $f\ne0$. It has exterior
degree one, whereas the image of $\Lambda^2 E^*$ under the reduced
differential has exterior degree three. Hence $d_3^{i,2}$ is
injective for $0\leq i\leq2$.

By the K\"unneth formula, $3H^j(E)=0$ for $j>0$. The integral Bockstein
identifies $E^*$ with $H^2(E)$ and $\Lambda^2 E^*$ with $H^3(E)$.
Inflation therefore gives the two displayed isomorphisms, since
$d_3u$ corresponds to $\omega$ up to sign. In total degree four,
$E_\infty^{2,2}=0$ by the preceding calculation. Multiplication by
$u$ from $E_3^{3,0}=H^3(E,\Z)$ to $E_3^{3,2}=H^3(E,\F_3)$ is
reduction modulo $3$, since $u$ generates $H^2(C_3)\cong\Z/3$.
By the product rule,
\[
 d_3(u^2)=2u\,d_3u=\pm 2\beta(\omega)\ne0.
\]
Since $u^2$ generates $E_3^{0,4}\cong\Z/3$, we have
$E_\infty^{0,4}=0$. Thus $H^4(P)$ is a quotient of $H^4(E)$
and is killed by $3$.

Finally, consider the extension $P\to N_3\to L_3$. We have
$H^1(P)=0$. The central involution of $L_3$ acts as $-1$ on $E^*$
\cite[p.~35]{JT}. Averaging over this involution gives
$H^i(L_3,E^*)=0$ for all $i$. Restriction to the subgroup
$2\mathrm{Suz}$ of index two and \cite[Theorem~6.8]{JT} give
$H^4(L_3)_{(3)}=0$. Thus the only terms that can contribute
to $H^4(N_3)_{(3)}$ are subquotients of
\[
 H^0(L_3,H^4(P))\quad\text{and}\quad
 H^1(L_3,\Lambda^2 E^*/\langle\omega\rangle).
\]
Both are killed by $3$. Consequently, $9H^4(N_3)_{(3)}=0$, and
restriction gives $9H^4(\M)_{(3)}=0$. Together with the bound at
$2$ and the vanishing at all other primes, this proves the lemma.
\end{proof}

\medskip
\noindent\textbf{Use of AI.}
The authors used OpenAI's ChatGPT to help develop and check mathematical
arguments and improve the exposition. The authors take full responsibility
for the content of this paper.

\end{document}